\documentclass[review]{elsarticle}
\usepackage{amsmath}
\usepackage{amsthm}
\usepackage{verbatim}
\usepackage{mathdots}\usepackage{mathrsfs}
\usepackage{amsfonts}
\usepackage{amsmath}
\usepackage{amsthm}
\usepackage{mathdots}
\usepackage{latexsym,amsfonts,amssymb}
\numberwithin{equation}{section}
\usepackage[top=3.2cm,bottom=2.2cm,left=2.5cm,right=2.5cm]{geometry}
\usepackage{hyperref}
\newtheorem{theorem}{Theorem}[section]
\newtheorem{lemma}[theorem]{Lemma}
\newtheorem{e-proposition}[theorem]{Proposition}

\newtheorem{remark}{\it Remark\/}

\allowdisplaybreaks[4]

\usepackage{lmodern}
\usepackage{xcolor}
\begin{document}

\begin{frontmatter}

\title{Nonuniform Berry--Esseen bounds for products of positive random matrices and multi-type branching processes in a random environment}
\author[mysecondaryaddress]{Yushao Wei}
\author[mysecondaryaddress]{Sheng Xiao}
\author[mysecondaryaddress]{Yingqiu Li\corref{mycorrespondingauthor}}
\cortext[mycorrespondingauthor]{Corresponding author}
\ead{liyq-2001@163.com}

\address[mysecondaryaddress]{\footnotesize{School of Mathematics and Statistics, Hunan First Normal University, Changsha 410205, Hunan, P.R. China\\
Hunan Provincial University Key Laboratory for Big Data Analysis and Application, Hunan First Normal University, Hunan 410205, China}}

\begin{abstract}
We study Gaussian approximation for the logarithmic population size of a supercritical
multitype branching process in an independent and identically distributed random
environment. Under two-sided moment assumptions on the positive mean matrices,
positive asymptotic variance, and an explicit harmonic-moment assumption on the
fundamental martingale limit, we prove nonuniform Berry--Esseen estimates with any
prescribed algebraic spatial weight. In particular, the error is bounded by
$C_{\delta,r}n^{-\delta/2}(1+|x|^r)^{-1}$ for every $0<\delta<1$ and $r>0$.
For random matrix products with a H\"older continuous terminal weight, the Gaussian
comparison uses the finite-time total mass; comparison with the stationary mass
includes a separate mixing term. The proofs combine spectral estimates,
exponential concentration, and a perturbation argument that requires no independence
between the matrix product and the branching correction.
\end{abstract}


\end{frontmatter}

\section{Introduction} 
The classical Galton–Watson (GW) branching process is a fundamental stochastic model for describing the evolution of population sizes across discrete generations, where all individuals follow an identical and time-homogeneous offspring distribution. Despite its wide applicability in basic probability theory, the homogeneous assumption severely restricts its capacity to model real-world populations subjected to fluctuating external conditions. To overcome this limitation, the multitype branching process in a random environment (MBPRE) has been proposed as a powerful and generalized stochastic framework. Different from the fixed reproduction law adopted in standard Galton–Watson processes, MBPRE introduces a sequence of time-dependent random environmental variables $\{\xi_n\}_{n\ge 1}$, such that the offspring distribution of each individual in the $n$-th generation is uniquely determined by the random environment $\xi_n$ at time $n$. This essential generalization significantly enriches the theoretical structure of branching process theory, allowing for more realistic and rigorous stochastic modeling of multi-component population systems. Meanwhile, the introduction of environmental randomness generates intricate probabilistic phenomena and substantial analytical difficulties that do not emerge in homogeneous GW models, motivating a large body of advanced theoretical research over the past five decades.

The theoretical investigation of branching processes in random environments originates from the pioneering work of Athreya and Karlin. In two landmark papers published in 1971, Athreya and Karlin established the foundational limit theorems and extinction probability criteria for single-type branching processes in random environments, laying the theoretical cornerstone for all subsequent studies of BPRE and MBPRE models \cite{ref1,ref2}. Early systematic theories of homogeneous branching processes were summarized in the classic monograph of Athreya and Ney \cite{ref3}, which provides essential theoretical support for the generalization from homogeneous environments to random environments. Further fundamental probabilistic properties of random matrix products, which constitute the core structural foundation of multi-type branching systems, were first explored by Furstenberg and Kesten \cite{ref13}, who established pioneering limit theories for products of independent random matrices.

Benefiting from its profound theoretical significance and extensive interdisciplinary applications, MBPRE theory has developed rapidly in recent decades. In the field of applied probability and mathematical physics, MBPREs are closely connected with random walks in random media, branching random walks and multiplicative cascade models. The classical limit behaviors of random walks in random environments were systematically investigated by Kesten, Kozlov and Spitzer \cite{ref4}, whose methods and conclusions have become standard tools for analyzing environmental stochasticity in branching systems. A comprehensive and up-to-date overview of discrete-time BPRE theories and applications can be found in the monograph of Kersting and Vatutin \cite{ref8}, which summarizes major progress, open problems and classical proof frameworks in this field. In biological and applied stochastic modeling, MBPRE serves as an effective tool for analyzing gene inheritance, virus propagation and cellular contamination dynamics, with classical convergence rate results for general branching processes established by Asmussen \cite{ref22}.

Existing research on MBPRE varies substantially across different criticality regimes, including subcritical, critical and supercritical cases. For critical and subcritical multi-type branching processes in i.i.d. random environments, scholars mainly focus on the asymptotic decay of survival probabilities and corresponding convergence rates. Vatutin and Dyakonova studied the non-extinction probability asymptotics for critical MBPRE and derived rigorous asymptotic estimates \cite{ref6}. Vatutin and Wachtel further investigated subcritical multi-type BPRE and established delicate asymptotic properties for subcritical population systems \cite{ref6y}. In addition, Peign\'{e}, Le Page and Pham obtained explicit convergence rate estimates for the survival probability of critical multi-type BPRE, providing quantitative results for critical and subcritical regimes \cite{ref5}.

For supercritical MBPRE, which dominate practical population growth modeling and constitute the core research object of this paper, the theoretical system has been greatly improved in recent years. An important development is the establishment of the Kesten–Stigum type theorem for supercritical MBPRE by Grama, Liu and Pin \cite{ref11}, which extends the classical deterministic-environment Kesten–Stigum limit theory to random environment settings and characterizes the almost sure asymptotic growth of normalized multi-type population vectors. Based on this fundamental theorem, Grama, Liu and Pin further established $L^p$ ($p>1$) convergence criteria for normalized population sizes in supercritical MBPRE \cite{ref11b}. Subsequent studies extended the theoretical framework to quantitative limit analysis: the authors derived harmonic moment asymptotics, uniform Berry–Esseen error bounds and Cram\'{e}r-type moderate deviation expansions for supercritical MBPRE, providing quantitative limit theorems \cite{ref11c,ref11d}. Earlier quantitative Gaussian approximation and large deviation theories for single-type BPRE were also established in \cite{ref11dq}, providing essential methodological references for multi-type generalization.

A core feature of supercritical MBPRE is the close relationship between population evolution and the asymptotic behavior of random matrix products. For positive random matrix systems, Hennion established fundamental limit theorems for products of positive random matrices, which provide key spectral analysis tools for multi-type branching recursion \cite{ref12}. In recent years, precise quantitative theories for random matrix products have achieved remarkable progress. Xiao, Grama and Liu established Berry–Esseen bounds and precise moderate deviation expansions for random matrix products, providing rigorous quantitative foundations for Gaussian approximation of matrix recursive systems \cite{ref2q}. The corresponding large deviation asymptotics and spectral gap properties of random matrix products and affine stochastic recursions were further supplemented and improved in \cite{ref5q,ref4q,ref8q}, while systematic theoretical summaries of random matrix recursion theory can be found in \cite{ref9q,ref6q}.

These advances in random matrix asymptotic theory further promote the quantitative analysis of branching random walks and multi-type branching processes. New results concerning Berry–Esseen bounds and precise deviation asymptotics for branching random walks driven by random matrix products have been recently established in \cite{ref10q,ref99q}, verifying the generality and feasibility of combining random matrix theory with branching process analysis. In addition, related studies on age-dependent branching processes and branching processes with immigration in random environments further enrich the theoretical boundary of BPRE systems \cite{ref23,ref7,ref5r}, demonstrating the wide extensibility of the MBPRE framework.

This paper concerns nonuniform Gaussian approximation for the logarithmic population norm. We use explicit two-sided moment conditions on the positive mean matrices, positive asymptotic variance, and a harmonic-moment condition on the fundamental martingale limit. The latter is stated as an additional hypothesis. Under these conditions we establish a spatially weighted Gaussian approximation with algebraic rate $n^{-\delta/2}$ for every fixed $0<\delta<1$. Optimality of these estimates is not asserted.

For random matrix products with a terminal H\"older weight, finite-time and stationary total masses need to be distinguished. Our nonuniform estimate matches the finite-time mass. Comparison with the stationary mass includes a separate exponentially small mixing term, which is necessary at the right endpoint.

Section 2 defines the model and states the main branching result. Section 3 gives the required nonuniform estimates for positive random matrix products. Section 4 proves the branching result using exponential control of the logarithmic correction and event inclusions that do not require independence between that correction and the environment.

\section{Notation and main results}
\noindent Let $\mathbb{N} = \{0, 1,\cdots\},$ and $\mathbf{1}_{A}$ be the indicator of a set $A.$ Equip $\mathbb{R}^{d}\ (d\geq 1)$ with the inner product $\langle\cdot,\cdot\rangle$ and the
$L^{1}$-norm $\Vert\cdot\Vert:$
\begin{align*}
\langle x,y\rangle:=\sum_{i=1}^{d}x(i)y(i) \   \  \mbox{and} \  \   \|x\|:=\sum_{i=1}^{d}|x(i)|, \  \    x=(x(i))_{1\leq i\leq d},y=(y(i))_{1\leq i\leq d}\in \mathbb{R}^{d}.
\end{align*}
For $1\leq i\leq d$ denote by $e_{i}$ for the d-dimensional vector with $1$ in the $i$-th place and
$0$ elsewhere. Let $\mathcal{M}_{d}(\mathbb{R})$ be the set of all $d \times d$ real matrices. For any $M\in\mathcal{M}_{d}(\mathbb{R}),$ define the following norm
$$\|M\|:=\sup_{\|x\|=1}\|Mx\|,$$
and write $M>0$ when each entry of $M$ is positive.

Let us define precisely the multi-type branching process in random environment
(MBPRE). The environment $\xi= (\xi_{n})_{n\geq0}$ is a sequence of i.i.d. random variables with values  in an abstract space $\mathbb{X}.$
Each realization of $\xi_{n}$ is associated with $d$ probability distributions on $\mathbb{N}^{d}$  characterized by their probability generating functions

$$f_{n}^{r}(s)=\sum_{k_{1},\cdots,k_{d}=0}^{\infty}p_{k_{1},\cdots,k_{d}}^{r}(\xi_{n})s_{1}^{k_{1}}\cdots s_{d}^{k_{d}},   \    \   s=(s_{1}, \cdots, s_{d})\in[0,1]^{d}.$$
A MBPRE $(Z_{n})$ in the random environment $\xi$ is a process with values in $\mathbb{N}^{d}$ such that for all $n\geq0, \  \ Z_{0}\in \mathbb{N}^{d}$  fixed,
\begin{align}\label{2.7}
\ Z_{n+1}=\sum_{r=1}^{d}\sum_{l=1}^{Z_{n}(r)}N_{l,n}^{r},
\end{align}
where $N_{l,n}^{r}(j)$ is the offspring number of type $j$ at time $n+1$ of the $l$-th particle of type $r$ in generation $n$, and $Z_{n}(j)$ represents the number of particles of type $j$ of some population in generation $n.$ Given the environment $\xi$, random vectors $N
_{l,n}^{r}=(N_{l,n}^{r}(1), \cdots , N_{l,n}^{r}(d)),$ indexed by $l\geq1,$ $n\geq0,$ $r \in\{1, \cdots, d\},$ are independent random vectors with probability generating function $f_{n}^{r}$.
Let $f_{n}:= (f_{n}^{1},\cdots, f_{n}^{d}).$

When $\xi$ is given,  the underlying probability is denoted by $\mathbb{P}_{\xi}$, which is called quenched law.
Let $\tau$ be the law of the environment $\xi$. Then, the total
probability $\mathbb{P},$  defined by $\mathbb{P}(dx, d\xi) = \mathbb{P}_{\xi}(dx)\tau(d\xi),$ is called annealed law. The
expectations with respect to $\mathbb{P}_{\xi}$ and $\mathbb{P}$ are denoted respectively by $\mathbb{E}_{\xi}$ and $\mathbb{E}$.
The quenched probability generating function of $N_{l,n}^{r}$ is
$$f_{n}^{r}(s) = \mathbb{E}_{\xi}\left(\prod_{j=1}^{d}
s_{j}^{N_{l,n}^{r}(j)} \right), \  \  s= (s_{1}, \cdots, s_{d})\in[0, 1]^{d}.$$
With our notation, the random mean matrices $M_{n}\in \mathcal{M}_{d}(\mathbb{R})$ whose entries are defined by
$$M_{n}(i, j) := \frac{\partial f_n^i}{\partial s_{j}} (\mathbf1) = \mathbb{E}_{\xi}[Z_{n+1}(j)|Z_{n} = e_{i}] , \  \  1\leq i, j\leq d, \  n \geq 0,$$
where $\frac{\partial f}{\partial s_{j}} (1)$ is the left derivative at $1 = (1,\cdots, 1) \in \mathbb{R}^{d} $ of the $d$-dimensional
probability generating function $f_{n}^{i}$ with respect to $s_{j}$. For each $1\leq i, j\leq d,$ $ M_{n}(i,j)$
represents the conditioned mean of the number of children of type $j$ produced by a particle of type $i$ at time $n.$
Since the sequence $(\xi_{n})$ is i.i.d., the sequence of random matrices $(M_{n})$ is i.i.d. Define matrix products
$$M_{k,n}:= M_{k}\cdots M_{n}, 0 \leq k\leq n.$$
Denote $(Z_{n})_{n\ge 0}$ by $(Z_{n}^{i})_{n\geq 0}$
when starting with one initial particle of type $i$ (namely $Z_{0} = e_{i}$).
Notice that
\begin{align}\label{2.6}
\mathbb{E}_{\xi}Z_{n+1}^{i}(j) = M_{0,n}(i,j), \ \  n\geq0, \  1\leq i, j \leq d.
\end{align}
Say the MBPRE $(Z_{n}^{i})_{n\geq 0}$ is supercritical (resp. subcritical or critical) if
$$\gamma:=\lim_{n\rightarrow\infty}\frac{1}{n}\mathbb{E}\log||M_{0,n-1}||>0\ (\mbox{resp.}\, \gamma<0\ \mbox{or}\ \gamma=0).$$

We assume throughout that the mean matrices are strictly positive almost surely; the moment assumptions are stated below. For any $n,\ k\geq0,$ let $\rho_{n,n+k}$ be the spectral radius of $M_{n,n+k}.$ By the Perron-Frobenius theorem (see e.g. \cite{ref3}), $\rho_{n,n+k}$ is a positive eigenvalue of $M_{n,n+k},$ and there exist positive left and right eigenvectors $V_{n,n+k}$ and $U_{n,n+k}$ associated to $\rho_{n,n+k}$, with the normalizations $\|U_{n,n+k}\|= 1$ and $\langle V_{n,n+k}, U_{n,n+k}\rangle = 1.$
Under certain conditions, from Hennion [\cite{ref12}, Lemma 3.3 and Theorem 1], the limit
\begin{align}\label{2.1}
U_{n,\infty} := \lim_{k\rightarrow\infty} U_{n,n+k }
\end{align}
exists a.s., with $U_{n,\infty} > 0$ a.s. and $\| U_{n,\infty}\| = 1$. In addition, there exist $\lambda_{n} > 0$ are random scalars called the pseudo-spectral radii of the random matrices $(M_{n})$, satisfy  the relation
\begin{align}\label{2.3}
M_{n}U_{n+1,\infty} = \lambda_{n}U_{n,\infty}.
\end{align}
By iteration (\ref{2.3}), we can obtain
\begin{align}\label{2.4}
M_{n,n+k}U_{n+k+1,\infty} = \lambda_{n,n+k}U_{n,\infty},
\end{align}
where $\lambda_{n,n+k} =\Pi_{r=n}^{n+k} \lambda_{r},$ $n, k > 0.$  Then we define non-negative martingale $(W_{n}^{i})$  as follows \cite{ref11} :
\begin{align}\label{2.5}
W_{0}^{i} = 1, \    \  W_{n}^{i} =  \frac{\langle Z_{n}^{i}, U_{n,\infty}\rangle}{\lambda_{0,n-1}U_{0,\infty}(i) }, \  \  n \geq 1.
\end{align}
By definition of the martingale ($W_{n}^{i}$), for any $n\geq1$
and $1\leq i\leq d $ we have, $\mathbb{P}$-a.s.,
$$\frac{\parallel Z_{n}^{i}\parallel}{\parallel M_{0,n-1}(i,\cdot)\parallel}\min_{1\leq j\leq d}U_{n,\infty}(j)\leq W_{n}^{i}\leq\frac{\parallel Z_{n}^{i}\parallel}{\parallel M_{0,n-1}(i,\cdot)\parallel}\frac{1}{\min_{1\leq j\leq d}U_{n,\infty}(j)}$$
From this, we obtain the two following inequalities: for all $n\geq1$
and $1\leq i\leq d$, $\mathbb{P}$-a.s.,
\begin{align}\label{3.1w}
\log \parallel Z_{n}^{i}\parallel \leq \log \parallel M_{0,n-1}(i,\cdot)\parallel+\log W_{n}^{i}-\min_{1\leq j\leq d}\log U_{n,\infty}(j),
\end{align}
\begin{align}\label{3.2w}
\log  \parallel Z_{n}^{i}\parallel \geq \log \parallel M_{0,n-1}(i,\cdot)\parallel+\log W_{n}^{i}+\min_{1\leq j\leq d}\log U_{n,\infty}(j).
\end{align}

Strict positivity implies the positivity condition
\begin{equation}\label{2.6a}
 \mathbb P\left(\bigcup_{n\geq0}\{M_{0,n}>0\}\right)=1.
\end{equation}
The sequences $(U_{n,\infty})$ and $(\lambda_n)$ are stationary. The process in \eqref{2.5} is a nonnegative mean-one martingale under both laws with respect to
\[
 \mathcal F_n=\sigma\big(\xi,N_{l,k}^r:k<n,\ l\geq1,\ 1\leq r\leq d\big).
\]
In particular, the entire environment is included in $\mathcal F_0$.
Let
$W^{i}:= \lim _{n\rightarrow+\infty} W_{n}^{i}$
be the a.s. limit of the martingale $(W^{i}_{n})$.

The martingale limit need not be positive without additional assumptions.
For the quantitative result below we impose mean preservation and a negative moment explicitly in \textbf{H5}.

\textbf{H1.}
The vector $p_{0}(\xi_{0})=(f_{0}^{1}(0),...,f_{0}^{d}(0))$ satisfies
\begin{align*}
p_{0}(\xi_{0})=0\  \ \mathbb{P}-a.s.
\end{align*}

Condition \textbf{H1} ensures that $\|Z_n^i\|\geq1$ almost surely, so its logarithm is well defined.

For $n\geq0$ and $p>1$, define
\[
 \theta_n(p)^p=\max_{1\leq r,j\leq d}
 \mathbb E_\xi\left|\frac{N_{1,n}^r(j)}{M_n(r,j)}-1\right|^p.
\]
\textbf{H2.} There exist $p\in(1,2]$ and $\eta\in(0,1)$ such that
\begin{equation}\label{eq:B2}
 \mathbb E\|M_0\|^\eta<\infty,\qquad
 \max_{1\leq r,j\leq d}\mathbb E M_0(r,j)^{-\eta}<\infty,\qquad
 \mathbb E\theta_0(p)^\eta<\infty.
\end{equation}
In particular all entries of $M_0$ are strictly positive almost surely. The first two conditions control the mean-matrix cocycle. The offspring moment controls the martingale increments in Section 4. Mean preservation and the negative moment needed for logarithmic estimates are explicitly imposed in \textbf{H5}.

\textbf{H3.} For some $\varepsilon\in(0,1]$,
\[
 \mathbb E|\log\|M_0\||^{2+\varepsilon}<\infty.
\]
Under \textbf{H1} and \textbf{H2}, this condition is automatic: the row sums of $M_0$ are at least one, so $\|M_0\|\geq1$, and its positive $\eta$-moment controls every fixed logarithmic moment.

Set
\[
 U_n:=U_{n,\infty},\qquad
 \Lambda_{0,n-1}:=\lambda_{0,n-1}.
\]
We use these shorter symbols in the proofs below. Define
\[
 A_n^i=\|M_{0,n-1}(i,\cdot)\|,\qquad
 \mathcal S=\{v\in\mathbb R_+^d:\|v\|=1\}.
\]
The positive matrix spectral estimates in Section 3 give the existence of
\begin{equation}\label{eq:varbranch}
 \sigma^2=\lim_{n\to\infty}\frac1n
 \mathbb E\big(\log\|M_{0,n-1}^{\mathsf T}v\|-n\gamma\big)^2,
 \qquad v\in\mathcal S,
\end{equation}
independently of $v$. This variance may be zero.

\textbf{H4.} The variance in \eqref{eq:varbranch} satisfies $\sigma^2>0$.

\textbf{H5.} For some $a>0$, the almost sure limits of the martingales in \eqref{2.5} satisfy
\begin{equation}\label{eq:B4}
 \mathbb E W^i=1\quad(1\leq i\leq d),\qquad
 \max_{1\leq i\leq d}\mathbb E(W^i)^{-a}<\infty.
\end{equation}
Here $(W^i)^{-a}=+\infty$ on $\{W^i=0\}$. Thus \textbf{H5} implies $W^i>0$ almost surely and $W_n^i\to W^i$ in $L^1$. It is an additional assumption of the present quantitative theorem.

\begin{theorem}\label{th1}
Assume \textbf{H1}, \textbf{H2}, \textbf{H4}, \textbf{H5}, and $\gamma>0$.
For every $0<\delta<1$ and $r>0$, there exists $C_{\delta,r}<\infty$ such
that, for all $n\geq1$, $1\leq i\leq d$, and $x\in\mathbb R$,
\begin{equation}\label{eq:mainalg}
 \left|\mathbb P\left(
 \frac{\log\|Z_n^i\|-n\gamma}{\sigma\sqrt n}\leq x
 \right)-\Phi(x)\right|
 \leq\frac{C_{\delta,r}}{n^{\delta/2}(1+|x|^r)}.
\end{equation}
Here $\Phi$ is the standard normal distribution function.
In particular, one may take $r=1+\delta'$ for $0<\delta'<\delta<1$.
\end{theorem}

\begin{remark}\label{rem:scope}
The rate parameter $\delta\in(0,1)$ in \eqref{eq:mainalg} is independent
of the moment exponent $\eta$. The constant $C_{\delta,r}$ may depend
on the law, $\delta$, and $r$, but is uniform in $n,i,x$.
Condition \textbf{H2} implies logarithmic moments of every fixed order.
The harmonic-moment condition \textbf{H5} remains an explicit assumption.
\end{remark}

\section{Nonuniform Berry-Esseen  bounds  for products of random matrices}
For any integer $d\geq1$, denote by $M(d,\mathbb{R})$ the set of all $d\times d$ real matrices. We consider products of allowable nonnegative matrices. Equip $\mathbb{R}^{d}$ with the $\ell^1$ norm $|\cdot|$ and let $||g||=\sup_{v\in\mathbb{R}^{d}\setminus{0}}|gv|/|v|$ be the operator norm for $g\in M(d,\mathbb{R})$. Denote by $\mathbb{P}^{d-1}_{+}$ the positive projective space of $\mathbb{R}^d$. Let  $(g_{n})_{n\geq 1}$ be a sequence of i.i.d. $d \times d$ real random matrices of the same law $\mu$ on $M(d,\mathbb{R})$. For any $n\geq 1$, consider the product $G_{n}=g_{n}\cdot\cdot\cdot g_{1}$ and the process
\begin{align*}
X_{n}^{x}=\mathbb{R}G_{n}v\in \mathbb{P}^{d-1}_{+},
\end{align*}
with the starting point  $x=\mathbb{R}v\in \mathbb{P}^{d-1}_{+}$. The norm cocycle is defined by
\begin{align*}
\sigma(G_{n},x)=\log\frac{|G_{n}v|}{|v|},
\end{align*}
where $x=\mathbb{R}v\in \mathbb{P}^{d-1}_{+}$.

The study of the asymptotic properties of the Markov chain $(X_{n}^{x})_{n\geq 1}$ and of the product $G_{n}$ has attracted a good deal of attention since the groundwork of Furstenberg and Kesten \cite{ref13} , where the strong law of large numbers (LLN) for the operator norm $||G_{n}|| $ has been established. A cornerstone result is the Berry–Esseen bound for the couple $(X_{n}^{x},\sigma(G_{n},x))$ has been established by Xiao, Grama and Liu \cite{ref2q}: for any $x\in \mathbb{R}$ and any Hölder continuous function $\varphi:\mathbb{P}^{d-1}_{+}\mapsto \mathbb{R}$, it holds uniformly in $x\in \mathbb{P}^{d-1}_{+}$ that
\begin{align*}
\left|\mathbb{E}\left[\varphi(X_n^x)\mathbf1_{\{(\sigma(G_n,x)-n\lambda)/(\sigma\sqrt n)\leq y\}}\right]
-v(\varphi)\Phi(y)\right| \leq \frac C{\sqrt n}\|\varphi\|_\alpha,
\end{align*}
Here $v$ is the stationary probability law of $X_n^x$ and $\Phi$ is the standard normal distribution function. The asymptotic variance is
\[
 \sigma^2=\lim_{n\to\infty}\frac1n\mathbb E[(\sigma(G_n,x)-n\lambda)^2].
\]
This variance is independent of the initial state $x$. The scalar $\sigma$ is distinct from the cocycle $\sigma(\cdot,\cdot)$.

The objective of this section is the finite-mass nonuniform bound stated in Theorem~\ref{th11}. The detailed contour argument is completed first, and the spatially weighted conclusion is then obtained by a separate concentration estimate.
\subsection{Definitions and Conditions}
Let $\mathbb{N}=\{0,1,2,\cdots\}$ and $\mathbb{N}^{*}=\mathbb{N}\backslash\{0\}. $
The real part, imaginary part and the conjugate of a complex number are denoted by $\mathcal{R}z, \mathbb{S}z$ and $\overline{z}$ respectively. 
For $y\in \mathbb{R}$, we write
\begin{align*}
\phi(y)=\frac{1}{\sqrt{2\pi}}e^{-\frac{y^{2}}{2}}, \quad\quad \Phi(y)=\int_{-\infty}^{y}\phi(t)dt.
\end{align*}

For $d\geq 2$, let $M(d,\mathbb{R})$ be the set of $d\times d$ matrices with entries in $\mathbb{R}$. We shall work with products of non-negative matrices. 
 A non-negative matrix $g\in M(d,\mathbb{R})$ is said to be allowable, if every row and every column of g has a strictly positive entry. Denote by $\mathcal{G}_{+}$ the multiplicative semigroup of allowable non-negative matrices of $M(d,\mathbb{R})$, which will
be called simply positive. We write $\mathcal{G}^{\circ}_{+}$ for the subsemigroup of  $\mathcal{G}_{+}$ with strictly positive entries.

We use the $\ell^1$ norm and identify positive projective directions with their normalized nonnegative representatives. 
Let  $\mathbb{R}^{d}_{+}$ be the nonnegative orthant $[0,\infty)^d$, and let
\begin{align*}
\mathbb{P}^{d-1}_{+}=\{x=\mathbb{R}v:v\in \mathbb{R}^{d}_{+}\setminus \{0\}\}
\end{align*}
be the set of directions corresponding to non-zero vectors in $\mathbb{R}^{d}_{+}$. To unify the exposition,
we use the symbol $\mathcal{S}$ to denote $\mathbb{P}_{+}^{d-1}$. 

 The space $\mathcal{S}$ is endowed with the metric $\mathbf{d}$: for positive matrices, $\mathbf{d}$ is the Hilbert cross-ratio metric, for any $x=\mathbb{R}v\in \mathbb{P}^{d-1}_{+}$ and $y=\mathbb{R}u\in \mathbb{P}^{d-1}_{+}$ with $|u|=|v|=1$,
 \begin{align*}
 \mathbf{d}(x,y)=\frac{1-m(v,u)m(u,v)}{1+m(v,u)m(u,v)},
 \end{align*}
where $m(v,u)=\sup{\alpha\geq0: \alpha u_{i}\leq v_{i}, \forall i=1,\cdots ,d}.$

Let $e(\mathcal S)$ be the space of Euclidean continuous complex-valued functions on the normalized positive simplex. Let \textbf{1} denote the
 constant function with value 1. Let $\alpha >0$. For any $\varphi \in e(\mathcal{S})$, set $||\varphi||_{\alpha}:=||\varphi||_{\infty}+[\varphi]_{\alpha}$, where
 \begin{align*}
 ||\varphi||_{\infty}:=\sup_{x\in\mathcal{S}}|\varphi(x)|, \quad\quad [\varphi]_{\alpha}:=\sup_{x\ne y,\ x,y\in\mathcal S}\frac{|\varphi(x)-\varphi(y)}{\mathbf{d}^{\alpha}(x,y)}.
 \end{align*}
Introduce the Banach space $\mathcal{B}_{\alpha}:= {\varphi \in e(\mathcal{S}):||\varphi||_{\alpha}<+\infty}.$
 
For $d=1$, $\mathcal S$ is a singleton and the H\"older seminorm is defined
to be zero. All operator statements below then have their scalar interpretation.

Assume that on some probability space $(\Omega, \mathcal{F}, \mathbb{P})$  we are given a sequence of i.i.d.
 random matrices $(g_{n})_{n\geq1}$ of the same law $\mu$ on $\mathcal{G}_{+}$. Set $G_{n}=g_{n}\cdot\cdot\cdot g_{1}$; then
for any starting point $x\in \mathcal{S}$ , the process
 \begin{align*}
 X_{0}^{x}=x, \quad \quad X_{n}^{x}=G_{n}\cdot x, \quad\quad n\geq 1
 \end{align*}
 forms a Markov chain on $\mathcal{S}$. Let
 \begin{align*}
\sigma(g,x)=\log \frac{|gv|}{|v|}
\end{align*}
be the norm cocycle, where $g\in \mathcal{G}_{+}$ and $x= \mathbb{R}v\in \mathbb{P}_{+}^{d-1}$. The goal of the present paper is to establish a nonuniform Berry–Esseen bound for the couple $(X_{n}^{x}, \sigma (G_{n}, x))$ with a target function $\psi$ on the Markov chain $(X_{n}^{x})$, for positive matrices.

For any $g\in M(d,\mathbb{R}),$ set 
\begin{align*}
||g||=\sup_{v\in\mathbb{R}^{d}\setminus{0}}\frac{|gv|}{|v|}\quad \quad and  \quad \quad \iota(g)=\inf_{v\in\mathbb{R}^{d}_{+}\setminus\{0\}}\frac{|gv|}{|v|},
\end{align*}
where $\iota(g)>0$ for both $g\in \mathcal{G}_{+}$. In the following we denote
\begin{align*}
N(g)=\max{||g||, \iota(g)^{-1}}.
\end{align*}

\textbf{A1.} There exists a constant $\eta_{0}\in (0,1)$ such that $\mathbb{E}[N(g_{1})^{\eta_{0}}]<+\infty $.

Fix a measurable set of allowable matrices of full $\mu$-measure, and let
$\Gamma_\mu$ be the multiplicative semigroup generated by that set.
All products below belong to it almost surely; nonallowable zero-probability
boundary matrices are not added by closure in the space of all real matrices.

For positive matrices, we use the allowability and positivity conditions.

\textbf{A2.} The matrices are allowable almost surely, and for some integer
$\ell\geq1$,
$\mathbb P(g_\ell\cdots g_1\in\mathcal G_+^\circ)>0$.
This is the positive-block form of the contraction condition. A strictly
positive product in the semigroup generated by the support gives this
probability condition, since strict positivity is open and multiplication
is continuous. Under H2 the transpose mean matrices satisfy it with $\ell=1$.

It follows from the Perron–Frobenius theorem that every $g\in \mathcal{G}_{+}^{0}$ has a dominant eigenvalue $\lambda_{g}>0$, with the corresponding eigenvector $v_{g}\in \mathbb{P}_{+}^{d-1}$.

Under Conditions $A1$ and $A2$ for positive matrices, there exists a unique $\mu$-stationary probability measure $v$ on $\mathcal{S}$ (see \cite{ref12,ref2q}):
 for any $\varphi \in e(\mathcal{S})$,
\begin{align*}
(\mu\ast v)(\varphi)=\int_{\mathcal{S}}\int_{\Gamma_{\mu}}\varphi(g_{1}\cdot x)\mu(dg_{1})v(dx)=\int_{\mathcal{S}}\varphi(x)v(dx)=v(\varphi).
\end{align*}

For positive matrices, it will be shown  that under Conditions $A1$ and $A2$, the asymptotic variance
\begin{align*}
\sigma^{2}=\lim_{n\rightarrow\infty}\frac{1}{n}\mathbb{E}[(\sigma(G_{n},x)-n\lambda)^{2}],
\end{align*}
exists with value in $[0,\infty).$ To establish the nonuniform Berry–Esseen theorem, we need the following condition:

\textbf{A3.} The asymptotic variance $\sigma^{2}$ satisfies $\sigma^{2}>0$.
\begin{theorem}\label{th11}
Under A1--A3, for every $q>0$ and $0<\delta<1$, there exists
$C_{\delta,q}<\infty$ such that, for all $n\geq1$, $x\in\mathcal S$,
$y\in\mathbb R$, and $\varphi\in\mathcal B_\alpha$,
\begin{align*}
 &\left|\mathbb E[\varphi(X_n^x)\mathbf1_{\{(\sigma(G_n,x)-n\lambda)/(\sigma\sqrt n)\leq y\}}]
       -\mathbb E[\varphi(X_n^x)]\Phi(y)\right|\\
 &\qquad\leq\frac{C_{\delta,q}\|\varphi\|_\alpha}
                     {n^{\delta/2}(1+|y|^q)}.
\end{align*}
Comparison with $v(\varphi)\Phi(y)$ includes the additional mixing term
$C\rho^n\|\varphi\|_\alpha\Phi(y)$. For $\varphi=\mathbf1$ its discrepancy is zero.
\end{theorem}

\textbf{Proposition 3.1}(Xiao, Grama and Liu \cite{ref2q}, Proposition 4.1). Assume that $F$ is non-decreasing on $\mathbb{R}$, and that $H$ is differentiable of bounded variation on $\mathbb{R}$ such that
\begin{align*}
\sup_{y\in\mathbb{R}}|H'(y)|<\infty.
\end{align*}
Suppose that $F(-\infty)=H(-\infty)$ and $F(\infty)=H(\infty)$. Let
\begin{align*}
f(t)=\int_{\mathbb{R}}e^{-ity}dF(y) \quad\quad\quad h(t)=\int_{\mathbb{R}}e^{-ity}dH(y), \quad\quad\quad t\in \mathbb{R}.
\end{align*}
Suppose that $r>0$ and that $f$ and $h$ have analytic extensions on $D_{r}$, where $D_{r}=\{z\in \mathbb{C}:|z|<r\}$, Then for any $T\geq r$,
\begin{align*}
\sup_{y\in \mathbb{R}}|F(y)-H(y)|&\leq \frac{1}{\pi}\sup_{y\leq0}|\int_{e_{r}^{-}}\frac{f(z)-h(z)}{z}e^{izy}e^{-ib\frac{z}{T}}dz|\nonumber\\
&+\frac{1}{\pi}\sup_{y>0}|\int_{e_{r}^{+}}\frac{f(z)-h(z)}{z}e^{izy}e^{-ib\frac{z}{T}}dz|\nonumber\\
&+\frac{1}{\pi}\sup_{y\leq0}|\int_{e_{r}^{-}}\frac{f(z)-h(z)}{z}e^{izy}e^{ib\frac{z}{T}}dz|\nonumber\\
&+\frac{1}{\pi}\sup_{y>0}|\int_{e_{r}^{+}}\frac{f(z)-h(z)}{z}e^{izy}e^{ib\frac{z}{T}}dz|\nonumber\\
&+\frac{1}{\pi}\int_{r\leq|t|\leq T}|\frac{f(t)-h(t)}{t}|dt\nonumber\\
&+\frac{2}{\pi T}\int_{-T}^{T}|f(t)-h(t)|dt+\frac{3b}{T}\sup_{y\in\mathbb{R}}|H'(y)|,
\end{align*}
where $\rho(y)=(1-\cos y)/(\pi y^2)$ for $y\ne0$ and
$\rho(0)=1/(2\pi)$ is a probability density, and $b>0$ is fixed with $\int_{-b}^{b}\rho(y)dy=\frac{3}{4}$, and $e_{r}^{-}$ and $e_{r}^{+}$ are semicircles given by
\begin{align}\label{(11)}
e_{r}^{-}=\{z\in \mathbb{C}:|z|=r,\mathbb{S}z<0\},\quad \quad e_{r}^{+}=\{z\in \mathbb{C}:|z|=r,\mathbb{S}z>0\}.
\end{align}

\subsection{Spectral gap theory}
This section is devoted to investigating the spectral gap properties of some linear operators
to be introduced below: the transfer operator $P_{z}$, its normalization $Q_{s}$ which is a Markov
operator, and the perturbed operator $R_{s,z}$, for real-valued s and complex-valued $z$. The
properties for these operators have been studied in recent years, for instance in \cite{ref6q},\cite{ref7q}, where various results have been established under different restrictions
on $s$ and $z$.

\textit{3.2.1. Properties of the transfer operator $P_{z}$}

Recall that the Banach space $\mathcal{B}_{\alpha} $ consists of all $\alpha$-Hölder continuous complex-valued functions on $\mathcal{S}$. We write $\mathcal{B}_{\alpha}'$  for the topological dual of $\mathcal{B}_{\alpha} $  endowed with the norm
\begin{align*}
||v||_{\mathcal{B}_{\alpha}'}=\sup_{\varphi\in \mathcal{B}_{\alpha}:||\varphi||_{\alpha}=1}|v(\varphi)|,
\end{align*}
for any linear functional $v\in \mathcal{B}_{\alpha}'$: Let $\mathcal{L}(\mathcal{B}, \mathcal{B})$ be the set of all bounded linear operators from $\mathcal{B}_{\alpha} $ to $\mathcal{B}_{\alpha} $ equipped with the operator norm $||\cdot||_{\mathcal{B}_{\alpha} \rightarrow \mathcal{B}_{\alpha}}$. Denote by $\rho(Q)$ the spectral radius of an operator $Q\in \mathcal{L}(\mathcal{B}, \mathcal{B})$.

For any $z\in \mathbb{C} $ with $|z|<\eta_{0}$, where $\eta_0$ is given in Condition A1, deﬁne the transfer
operator $P_{z}$ as follows: for any $\varphi\in e(\mathcal{S})$,
\begin{align*}
P_{z}\varphi(x)=\mathbb{E}[e^{z\sigma(g_{1},x)}\varphi(g_1\cdot x)],
\end{align*}
The transfer operator $P_{z}$ acts from $e(\mathcal{S})$ to the space of bounded functions on $\mathcal{S}$. The
proposition stated below gives the spectral gap properties of the operator $P_{z}$ for $z$ in
a small enough neighborhood of 0 in the complex plane. In the sequel, even if it is not
stated explicitly, we assume that $\alpha>0$ is a sufﬁciently small constant.

\textbf{Proposition 3.2} (Xiao, Grama and Liu \cite{ref2q}, Proposition 3.1). Assume that $\mu$ satisfies Conditions A1 and A2 for positive matrices. Then $P_{z}\in \mathcal{L}(\mathcal{B}, \mathcal{B})$ for any
 $z\in B_{\eta_{0}/2}(0)$, and the mapping $z\mapsto P_z$ from $B_{\eta_0/2}(0)$ into $\mathcal L(\mathcal B_\alpha,\mathcal B_\alpha)$ is analytic for $\alpha>0$ small enough, where $\eta_{0}>0$ is given in Condition $A1$. Moreover, there exists a constant $\eta>0$ such that for any $z\in B_{\eta}(0)$ and $n\geq 1$, we have the decomposition
 \begin{align*}
P_{z}^{n}=\kappa^{n}(z)M_{z}+L_{z}^{n},
\end{align*}
where the operator $M_{z}:=v_{z}\bigotimes r_{z}$ is a rank one projection on $\mathcal{B}_{\alpha}$ defined by
\begin{align*}
M_{z}\varphi=\frac{v_{z}(\varphi)}{v_{z}(r_{z})}r_{z},
\end{align*}
 for any $\varphi \in \mathcal{B}_{\alpha}$ ,and the mappings on $B_{\eta}(0)$
 \begin{align*}
z\mapsto \kappa(z)\in \mathbb{C}, \quad \quad z\mapsto r_{z}\in \mathcal{B}_{\alpha}, \quad \quad z\mapsto v_{z}\in \mathcal{B}_{\alpha}', \quad \quad z\mapsto L_{z}\in\mathcal{L}(\mathcal{B}_{\alpha}, \mathcal{B}_{\alpha})
\end{align*}
are unique under the normalization conditions $v(r_{z})=1$ and $v_{z}(1)=1$, where $v$ is the stationary probability; all these mappings are analytic in $B_{\eta}(0)$, and possess the following
properties:
(a) for any $z\in B_{\eta}(0)$, it holds that $M_{z}L_{z}=L_{z}M_{z}=0$,

(b) for any $z\in B_{\eta}(0), P_{z}r_{z}=\kappa(z)r_{z}$ and $v_zP_z=\kappa(z)v_z$,

(c) $\kappa(0)=1, r_{0}=1, v_0=v$ and $\kappa(s)$ and $r_{s}$ are real-valued and satisfy $\kappa(s)>0$ and $r_{s}(x)>0$ for any $s\in(-\eta, \eta)$ and $x\in S$ ,

 (d) for any $k\in \mathbb{N}$, there exist constants $C_{k}>0$ and $0<a_{1}<a_{2}<1$ such that
 \begin{align*}
|\kappa(z)|>1-a_{1}, \quad\quad  ||\frac{d^{k}}{dz^{k}}L_{z}^{n}||_{\mathcal{B}_{\alpha}\rightarrow \mathcal{B}_{\alpha}}\leq C_{k}(1-a_{2})^{n}, \quad\quad for\quad all\quad z\in B_{\eta}(0).
\end{align*}

\paragraph{Verification of the spectral input.}
For the bounded Hilbert metric, allowable matrices are nonexpanding.
Their contraction coefficient $\tau(g)$ lies in $[0,1]$, is strictly
less than one for a strictly positive matrix, and is submultiplicative.
By A2, $q_{\alpha,\ell}=\mathbb E\tau(G_\ell)^\alpha<1$.
Separate $n$ into independent blocks of length $\ell$ and a remainder.
Then $\mathbb E\tau(G_n)^\alpha\leq
q_{\alpha,\ell}^{\lfloor n/\ell\rfloor}\leq C\vartheta^n$
for some $\vartheta\in(0,1)$. Coupling two states with the same matrices gives
\[
 [P_0^n\varphi]_\alpha\leq C\vartheta^n[\varphi]_\alpha,\qquad
 \|P_0^n\varphi-v(\varphi)\|_\infty
 \leq C\vartheta^n[\varphi]_\alpha.
\]
The stationary probability exists by the Feller property on the compact
positive simplex. The coupling proves uniqueness and the displayed
convergence. Together the two bounds give a spectral gap on $\mathcal B_\alpha$.

For the perturbation, $|\sigma(g,x)|\leq\log N(g)$, and
\[
 [\sigma(g,\cdot)]_\alpha\leq C_\alpha N(g)^{2\alpha}
 \quad(0<\alpha\leq1).
\]
Indeed the norm lies between $\iota(g)$ and $\|g\|$, normalized positive
representatives satisfy $|u-v|\leq C\mathbf d(u,v)$, and
$\log(1+t)\leq C_\alpha t^\alpha$. Operator derivatives of $P_z$ are
therefore dominated by
$C_k(1+\log N(g))^{k+1}N(g)^{|\operatorname{Re}z|+2\alpha}$.
Choose $2\alpha+|\operatorname{Re}z|<\eta_0$ with a fixed positive margin.
A1 gives integrability and operator-norm analyticity. Analytic
perturbation of the simple eigenvalue one yields the stated spectral
decomposition; Cauchy estimates give the derivative bounds on smaller
discs. The argument uses the positive-cone lower norm and allows singular
positive matrices.

Fix the analytic branch $\Lambda(z)=\log\kappa(z)$ with $\Lambda(0)=0$.
Differentiating the spectral decomposition gives
$\lambda=\Lambda'(0)$ and $\sigma_s^2=\Lambda''(s)$.
In fact the logarithm of the moment-generating function and its first
two derivatives equal $n\Lambda(s)$, $n\Lambda'(s)$,
$n\Lambda''(s)$, respectively, up to bounded terms on a smaller
neighborhood. At zero this identifies the variance defined above.
For the $\ell^1$ norm, $\|G_n\|=\max_j|G_ne_j|$.
The derivative estimates and the second-moment bound for these finitely many
cocycles imply $\mathbb E\log\|G_n\|=n\Lambda'(0)+O(\sqrt n)$.
Thus this drift is also the operator-norm Lyapunov exponent.
By A3 it is bounded away from zero on some interval $|s|\leq s_0$.

\textit{3.2.2  Definition of the change of measure  $\mathbb{Q}_{s}^{x}$}

Proposition 3.2 permits the change of measure developed in \cite{ref2q} for all sufficiently small real parameters of either sign.  For
 any $s\in (-\eta, \eta), x\in S$ and $g\in \Gamma_{\mu}$, denote
 \begin{align}
q_{n}^{s}(x,g)=\frac{e^{s\sigma(g,x)}}{\kappa^{n}(s)}\frac{r_{s}(g\cdot x)}{r_{s}(x)}, \quad\quad n\geq 1.
\end{align}
Then $(q_{n}^{s}) $satisfies the property: for any $n,m\geq 1$ and $g_{1}, g_{2}\in \Gamma_{\mu}$ ,
 \begin{align}
q_{n}^{s}(x,g_{1})q_{m}^{s}(g_{1}x, g_{2})=q_{n+m}^{s}(x,g_2g_1).
\end{align}
 Since $\kappa(s)$ and $r_{s}$ are strictly positive, it follows that $q_{n}^{s}(x,G_{n})\mu(dg_{1})\cdots \mu(dg_{n}), n\geq 1$ is a sequence of probability measures, and forms a projective system on $M(d, \mathbb{R})^{\mathbb{N}^{*}}$. By the Kolmogorov extension theorem, there is a unique probability measure  $\mathbb{Q}_{s}^{x}$ on
 $M(d, \mathbb{R})^{\mathbb{N}^{*}}$ with marginals  $q_{n}^{s}(x,G_{n})\mu(dg_{1})\cdots \mu(dg_{n})$. Denote by $\mathbb{E}_{\mathbb{Q}_{s}^{x}}$ 
the corresponding expectation. For any $n\in \mathbb{N}$ and any bounded measurable function $h$ on $(S\times \mathbb{R})^{n}$.
 it holds that for any $s\in (-\eta, \eta), x\in S$,
  \begin{align*}
&\frac{1}{\kappa^{n}(s)r_{s}(x)}\mathbb{E}[r_{s}(X_{n}^{x})e^{s\sigma(G_{n},x)}h(X_{1}^{x}, \sigma(G_{1},x),\cdots X_{n}^{x}, \sigma(G_{n},x))]\nonumber\\
&=\mathbb{E}_{\mathbb{Q}_{s}^{x}}[h(X_{1}^{x}, \sigma(G_{1},x),\cdots X_{n}^{x}, \sigma(G_{n},x)].
\end{align*}
 
The transition operator and stationary probability under the changed law are
\[
 Q_s\varphi(x)=\frac{P_s(\varphi r_s)(x)}{\kappa(s)r_s(x)},\qquad
 \pi_s(\varphi)=\frac{v_s(\varphi r_s)}{v_s(r_s)}.
\]
The eigenfunction identity gives $Q_s\mathbf1=\mathbf1$; the left
eigenfunctional identity gives $\pi_sQ_s=\pi_s$.

\textit{3.2.3 Spectral gap properties of the perturbed operator $R_{s,z}$}

For any $s\in (-\eta, \eta)$ and $z\in \mathbb{C}$ such that $s+\mathcal{R}z\in(-\eta_{0}, \eta_{0})$, define the perturbed operator $R_{s,z}$ as follows: for any $\varphi\in \mathcal{B}_{\alpha}$,
\begin{align}\label{444a}
R_{s,z}\varphi(x)=\mathbb{E}_{\mathbb{Q}_{s}^{x}}[e^{z(\sigma(g_1,x)-\Lambda'(s))}\varphi(X_{1}^{x})], \quad\quad\quad x\in \mathcal{S}.
\end{align}
With some calculations using \ref{444a}, it follows that for any $n\geq1$,
\begin{align}
R_{s,z}^n\varphi(x)=\mathbb{E}_{\mathbb Q_s^x}[e^{z(\sigma(G_n,x)-n\Lambda'(s))}\varphi(X_{n}^{x})], \quad\quad\quad x\in \mathcal{S}.
\end{align}
\textbf{Proposition 3.3}(Xiao, Grama and Liu \cite{ref2q}, Proposition 3.8).
Assume the conditions of Proposition 3.2. Then there exist $\eta>0$ and $\delta\in(0,\eta)$ such that for any $s\in (-\eta, \eta)$ and $z\in B_{\delta}(0)$,
\begin{align}\label{(291)}
R_{s,z}^n=\lambda_{s,z}^n\Pi_{s,z}+N_{s,z}^n, \quad n\geq 1, 
\end{align}
\begin{align}\label{(292)}
\lambda_{s,z}=e^{\Lambda(s+z)-\Lambda(s)-\Lambda'(s)z},
\end{align}
and for $\varphi \in \mathcal B_\alpha$,
\begin{align}
\Pi_{s,z}(\varphi)(x)=\frac{v_{s+z}(\varphi r_s)}{v_{s+z}(r_{s+z})}\frac{r_{s+z}(x)}{r_s(x)}.
\end{align}
\begin{align}
N_{s,z}^{n}(\varphi)=e^{-n[\Lambda(s)+\Lambda'(s)z]}\frac{L_{s+z}^{n}(\varphi r_{s})}{r_{s}}.
\end{align}
 where $r_{z}, v_{z}$ and $L_{z}$ are given in Proposition 3.2. In addition, we have:
 
(a)  for fixed $s$, the mappings
 \begin{align*}
&z\mapsto \Pi_{s,z}: B_{\delta}(0)\rightarrow \mathcal{L}(\mathcal{B}_{\alpha}, \mathcal{B}_{\alpha}),\nonumber\\
&z\mapsto N_{s,z}: B_{\delta}(0)\rightarrow \mathcal{L}(\mathcal{B}_{\alpha}, \mathcal{B}_{\alpha}),\nonumber\\
& z\mapsto \lambda_{s,z}: B_{\delta}(0)\rightarrow \mathbb{C}
\end{align*}
 are analytic,
 
(b)  for fixed  $s$ and $z, \Pi_{s,z}$ is a rank-one projection with $\Pi_{s,0}(\varphi)(x)=\pi_{s}(\varphi)$ for any
$\varphi\in \mathcal{B}_{\alpha}$  and  $x\in S$ ,and $\Pi_{s,z}N_{s,z}=N_{s,z}\Pi_{s,z}=0$,
 
 (c) for any $k\in \mathbb{N}$, there exist constants $C_{k}>0$ and $0<a<1$ such that
\begin{align}\label{650}
\sup_{s\in (-\eta, \eta)}\sup_{z\in B_{\delta}(0)}||\frac{d^{k}}{dz^{k}}\Pi_{s,z}||_{\mathcal{B}_{\alpha}\rightarrow \mathcal{B}_{\alpha}}\leq C_{k},
\end{align}
\begin{align}\label{750}
\sup_{s\in (-\eta, \eta)}\sup_{z\in B_{\delta}(0)}||\frac{d^{k}}{dz^{k}}N_{s,z}^n||_{\mathcal{B}_{\alpha}\rightarrow \mathcal{B}_{\alpha}}\leq C_{k}a^{n}.
\end{align}

We present a non-uniform Berry-Essen bounds under the changed measure $\mathbb{Q}_{s}^{x}$.
\begin{theorem}\label{th2}
Under A1--A3, there exists $s_0>0$ such that, for every $q>0$ and
$0<\delta<1$, all $n\geq1$, $|s|\leq s_0$, $x\in\mathcal S$,
$y\in\mathbb R$, and $\varphi\in\mathcal B_\alpha$,
\begin{align*}
 &\left|\mathbb E_{\mathbb Q_s^x}[\varphi(X_n^x)\mathbf1_{\{(\sigma(G_n,x)-n\Lambda'(s))/(\sigma_s\sqrt n)\leq y\}}]
       -\mathbb E_{\mathbb Q_s^x}[\varphi(X_n^x)]\Phi(y)\right|\\
 &\qquad\leq\frac{C_{\delta,q}\|\varphi\|_\alpha}
                     {n^{\delta/2}(1+|y|^q)}.
\end{align*}
The constant is uniform over the displayed variables.
\end{theorem}

Theorem 3.1 follows from the above theorem taking $s=0$ and recalling the fact that $\Lambda'(0)=\lambda, \sigma_{0}=\sigma$.
\subsection{Proof of Theorem \ref{th2}}
The proof follows the original decomposition into $I_1,I_2,I_3,I_4$.
The contour estimates first give a uniform approximation. We then combine it
with exponential concentration to obtain the spatial weight. These two steps
must be distinguished, because the supremum remainder in the smoothing
inequality is independent of the current value of $y$.

By decreasing the spectral neighborhoods, fix $s_0>0$ and constants
$0<\underline\sigma\leq\overline\sigma<\infty$ such that
$\underline\sigma\leq\sigma_s\leq\overline\sigma$ for $|s|\leq s_0$.
All constants in this proof are uniform in $s,x,n$. We first take real
$\varphi\geq0$ and write
\[
 T_{n,s}^x=\frac{\sigma(G_n,x)-n\Lambda'(s)}{\sigma_s\sqrt n},
 \qquad M_{n,s}^x=\mathbb E_{\mathbb Q_s^x}\varphi(X_n^x).
\]
Define the two finite measures through their distribution functions
\begin{align*}
 F(y)&=\mathbb E_{\mathbb Q_s^x}
       [\varphi(X_n^x)\mathbf1_{\{T_{n,s}^x\leq y\}}],\\
 H(y)&=M_{n,s}^x\Phi(y).
\end{align*}
Their total masses agree. Their Fourier--Stieltjes transforms are
\begin{align}
 f(z)&=R_{s,-iz/(\sigma_s\sqrt n)}^n\varphi(x),\label{(12.91)}\\
 h(z)&=e^{-z^2/2}R_{s,0}^n\varphi(x).\label{(2.9111)}
\end{align}
For a sufficiently small fixed $\delta_1>0$, these are analytic on a
neighborhood of the closed disc $|z|\leq2r_n$, where
$r_n=\delta_1\sqrt n$. We use the single choice
\[
 T=r_n=\delta_1\sqrt n
\]
throughout the smoothing argument. In particular, the intermediate-frequency
term $I_2$ is zero.

For clarity we restate the decomposition supplied by Proposition 3.1:
\begin{equation}\label{(12)}
 \sup_{y\in\mathbb R}|F(y)-H(y)|
 \leq \frac1\pi(I_1+I_2+I_3+I_4),
\end{equation}
where
\begin{align}
 I_1&=\frac{3b\pi}{T}\sup_y|H'(y)|,\qquad I_2=0,\nonumber\\
 I_3&=\sum_{\epsilon=\pm1}\left\{
 \sup_{y\leq0}\left|\int_{e_{r_n}^-}
 \frac{f(z)-h(z)}z e^{izy}e^{\epsilon ibz/T}\,dz\right|
 +\sup_{y>0}\left|\int_{e_{r_n}^+}
 \frac{f(z)-h(z)}z e^{izy}e^{\epsilon ibz/T}\,dz\right|
 \right\},\label{(2.1)}\\
 I_4&=\frac2T\int_{-T}^T|f(t)-h(t)|\,dt.\nonumber
\end{align}
Our first objective is the uniform estimate
\begin{equation}\label{(2.2)}
 I_1+I_2+I_3+I_4\leq C n^{-1/2}\|\varphi\|_\alpha.
\end{equation}

\paragraph{Control of $I_1$ and $I_2$.}
Since $\mathbb Q_s^x$ is a probability measure,
\begin{equation}\label{(2.3)}
 0\leq M_{n,s}^x\leq\|\varphi\|_\infty.
\end{equation}
Consequently,
\begin{equation}\label{(2.4)}
 |H'(y)|\leq\|\varphi\|_\infty(2\pi)^{-1/2}e^{-y^2/2},
\end{equation}
but its supremum is a constant, rather than a function of the current $y$.
Thus the required bounds are
\begin{align}
 I_1&\leq C n^{-1/2}\|\varphi\|_\alpha,\label{(2.41)}\\
 I_2&=0.\label{(2.42)}
\end{align}
The spatial weight will be supplied after the uniform estimate has been
proved.

\paragraph{Spectral decomposition of the contour integrand.}
Put $w(z)=-iz/(\sigma_s\sqrt n)$, and abbreviate
$\lambda_s(w)=\lambda_{s,w}$. Equations \eqref{(291)}--\eqref{(292)}
give the exact decomposition
\begin{equation}\label{(2.5)}
 f(z)-h(z)=J_1(z)+J_2(z)+J_3(z),
\end{equation}
where
\begin{align}
 J_1(z)&=\pi_s(\varphi)
     \{\lambda_s(w(z))^n-e^{-z^2/2}\},\label{(2.6)}\\
 J_2(z)&=\lambda_s(w(z))^n
       \{\Pi_{s,w(z)}\varphi(x)-\pi_s(\varphi)\},\label{(2.61)}\\
 J_3(z)&=N_{s,w(z)}^n\varphi(x)
       -e^{-z^2/2}N_{s,0}^n\varphi(x).\label{(2.62)}
\end{align}
Each $J_j$ vanishes at zero. Therefore $J_j(z)/z$ has a removable
singularity there. For the lower semicircle, let
\begin{equation}\label{(2.7)}
 A_j(y,\epsilon)=\left|\int_{e_{r_n}^-}
       \frac{J_j(z)}z e^{izy}e^{\epsilon ibz/T}\,dz\right|,
 \qquad y\leq0,\quad\epsilon=\pm1.
\end{equation}
It suffices to estimate these three terms and their upper-semicircle
counterparts.

\begin{lemma}\label{lem3.1}
If $g$ is analytic on a convex domain $D\subset\mathbb C$, then, for
$z_1,z_2\in D$ and an integer $k\geq1$,
\[
 \left|g(z_2)-\sum_{j=0}^{k-1}
       \frac{g^{(j)}(z_1)}{j!}(z_2-z_1)^j\right|
 \leq\frac{|z_2-z_1|^k}{k!}
       \sup_{z\in[z_1,z_2]}|g^{(k)}(z)|.
\]
In particular $|e^z-1|\leq |z|e^{\max(0,\operatorname{Re}z)}$.
\end{lemma}
\begin{proof}
Apply the integral form of Taylor's theorem to
$t\mapsto g(z_1+t(z_2-z_1))$, $0\leq t\leq1$. The remainder equals
\[
 \frac{(z_2-z_1)^k}{(k-1)!}
 \int_0^1(1-t)^{k-1}g^{(k)}(z_1+t(z_2-z_1))\,dt.
\]
Its absolute value gives the first assertion. For the second, use
$e^z-1=z\int_0^1e^{tz}\,dt$.
\end{proof}

We need a bound on the full analytic remainder, including its dependence
on the imaginary displacement. Define
\begin{equation}\label{(098)}
 B_{n,s}(z)=n\left\{\Lambda(s+w(z))-\Lambda(s)
       -\Lambda'(s)w(z)-\tfrac12\sigma_s^2w(z)^2\right\}.
\end{equation}
Analyticity and the uniform bound on $\Lambda'''$ imply
\begin{equation}\label{eq:fullremainder}
 |B_{n,s}(z)|\leq C\frac{|z|^3}{\sqrt n}.
\end{equation}
For $z=t-iv$, $|t|\leq r_n$, $0\leq v\leq r_n$, we can choose
$\delta_1$ small enough that
\begin{equation}\label{(777)}
 |B_{n,s}(t-iv)|\leq\frac18(t^2+v^2).
\end{equation}
Indeed, $|z|\leq\sqrt2\delta_1\sqrt n$, so the right side of
\eqref{eq:fullremainder} is at most
$C\sqrt2\delta_1(t^2+v^2)$. This controls the entire Taylor remainder.
There is no assumption that its terms of order four and higher vanish
with $n$ on this expanding rectangle. The exact exponential identity is
\begin{equation}\label{eq:eigen-gaussian}
 \lambda_s(w(z))^n=e^{-z^2/2}e^{B_{n,s}(z)}.
\end{equation}

\begin{lemma}\label{lem3.2}
For $\delta_1$ as above,
\[
 \sup_{y\leq0,\,\epsilon=\pm1}A_1(y,\epsilon)
 \leq Cn^{-1/2}\|\varphi\|_\alpha.
\]
The lower-semicircle integral can be bounded by a vertical contribution
$A_{11}$ and a horizontal contribution $A_{12}$ as in the original
saddle-point decomposition.
\end{lemma}
\begin{proof}
Write $Y=-y\geq0$ and
\begin{equation}\label{(345)}
 v=y_n=\min(Y,r_n).
\end{equation}
The stationary point of $-z^2/2+izy$ is $z=iy=-iY$.
If $Y\leq r_n$, the horizontal segment below passes through that point.
If $Y>r_n$, the segment passes through the admissible point $-ir_n$.
Set
\begin{equation}\label{(1098)}
 h_1(z)=\frac{e^{B_{n,s}(z)}-1}{z}e^{\epsilon ibz/T}.
\end{equation}
This is analytic on the disc in question, including at zero. Cauchy's
theorem deforms the lower semicircle to the path from $-r_n$ down to
$-r_n-iv$, across to $r_n-iv$, and up to $r_n$. All points lie in
$|z|<2r_n$. Consequently,
\begin{equation}\label{(66)}
 A_1(y,\epsilon)
 \leq C\|\varphi\|_\alpha(A_{11}+A_{12}),
\end{equation}
where $A_{11}$ is the sum of the absolute integrals on the two vertical
segments, and $A_{12}$ is the absolute integral on the horizontal segment.
The constant includes $|\pi_s(\varphi)|\leq C\|\varphi\|_\alpha$.

\emph{Control of $A_{11}$.}
On $z=\pm r_n-it$, $0\leq t\leq v$, the real part of the Gaussian
phase is
\begin{equation}\label{(6a6)}
 \operatorname{Re}(-z^2/2+izy)
       =-r_n^2/2+t^2/2-tY.
\end{equation}
The sign of $t^2/2$ is positive. Since $t\leq Y$, its sum with $-tY$
is at most $-tY/2$. By the previous lemma and
\eqref{eq:fullremainder},
\[
 |h_1(z)|\leq
 \frac{C|z|^2}{\sqrt n}e^{|B_{n,s}(z)|}.
\]
The multiplier $e^{\epsilon ibz/T}$ is bounded by $e^b$ because
$t\leq r_n=T$. Thus \eqref{(777)} and $|z|^2\leq2r_n^2$ give
\begin{align}
 A_{11}
 &\leq \frac{Cr_n^2}{\sqrt n}e^{-3r_n^2/8}
       \int_0^{\min(Y,r_n)}e^{-3tY/8}\,dt \nonumber\\
 &\leq \frac{Cr_n^2e^{-3r_n^2/8}}{\sqrt n(1+Y)}
 \leq \frac C{\sqrt n(1+Y)}.\label{(67)}
\end{align}
To justify the middle inequality, use the upper bound $Y\leq1$ for
the integration length when $Y\leq1$, and integrate to infinity when
$Y>1$. The last step uses boundedness of $u^2e^{-3u^2/8}$.

\emph{Control of $A_{12}$.}
The change of variable $z=t-iv$ yields
\begin{equation}\label{(2.66)}
 A_{12}\leq e^{v^2/2-vY}
        \int_{-r_n}^{r_n}e^{-t^2/2}|h_1(t-iv)|\,dt.
\end{equation}
The same estimates now give
\begin{equation}\label{(2.67)}
 |h_1(t-iv)|\leq
 \frac{C(t^2+v^2)}{\sqrt n}e^{(t^2+v^2)/8}.
\end{equation}
The terms involving $v$ must be combined with the prefactor in
\eqref{(2.66)}; they cannot be discarded at $t=0$. Since $Y\geq v$,
\begin{align}
 A_{12}
 &\leq\frac C{\sqrt n}e^{5v^2/8-vY}
       \int_{-\infty}^{\infty}e^{-3t^2/8}(t^2+v^2)\,dt\nonumber\\
 &\leq\frac C{\sqrt n}(1+v^2)
       e^{-3v^2/8-v(Y-v)}
 \leq\frac C{\sqrt n}.\label{(2.70)}
\end{align}
This proves the lemma and retains the two separate contributions of
the rectangular contour.
\end{proof}

\begin{lemma}\label{lem3.2:retained2}
Uniformly in $y\leq0$ and $\epsilon=\pm1$,
\[
 A_2(y,\epsilon)\leq Cn^{-1/2}\|\varphi\|_\alpha.
\]
\end{lemma}
\begin{proof}
Set
\[
 D_s(z)=\Pi_{s,w(z)}\varphi(x)-\pi_s(\varphi).
\]
Analyticity of the projection and $\Pi_{s,0}\varphi=\pi_s(\varphi)$ give
\begin{equation}\label{(778)}
 |D_s(z)|\leq C\|\varphi\|_\alpha|z|/\sqrt n.
\end{equation}
Thus $D_s(z)/z$ extends analytically to zero and is bounded by
$C\|\varphi\|_\alpha/\sqrt n$. The function
\[
 h_2(z)=e^{B_{n,s}(z)}\frac{D_s(z)}z e^{\epsilon ibz/T}
\]
is analytic on the same rectangle. As before deform the lower semicircle
into its vertical and horizontal parts, denoted $A_{21}$ and $A_{22}$.

On the vertical segments, use
\eqref{(6a6)}, \eqref{(777)}, and \eqref{(778)} to obtain
\begin{align}
 A_{21}
 &\leq\frac{C\|\varphi\|_\alpha}{\sqrt n}
       e^{-3r_n^2/8}\int_0^{\min(Y,r_n)}e^{-3tY/8}\,dt\nonumber\\
 &\leq\frac{C\|\varphi\|_\alpha e^{-3r_n^2/8}}
              {\sqrt n(1+Y)}.\label{(677)}
\end{align}
On the horizontal segment,
\begin{align}
 A_{22}
 &\leq \frac{C\|\varphi\|_\alpha}{\sqrt n}
       e^{5v^2/8-vY}\int_{-\infty}^{\infty}e^{-3t^2/8}\,dt\nonumber\\
 &\leq \frac{C\|\varphi\|_\alpha}{\sqrt n}
       e^{-3v^2/8-v(Y-v)}
 \leq\frac{C\|\varphi\|_\alpha}{\sqrt n}.\label{(654)}
\end{align}
In particular the first-order projection term is of order $n^{-1/2}$,
rather than $n^{-1}$. This order is sufficient in the smoothing argument.
\end{proof}

\begin{lemma}\label{lem3.3}
Uniformly in $y\leq0$ and $\epsilon=\pm1$,
\[
 A_3(y,\epsilon)\leq Cn^{-1/2}\|\varphi\|_\alpha.
\]
\end{lemma}
\begin{proof}
Let $E(z)=J_3(z)$. Its value at zero is zero. The spectral remainder
and its first derivative with respect to $w$ are bounded by $C\rho^n$
on the relevant complex neighborhood. Differentiating $E$ with respect
to $z$ gives
\[
 E'(z)=-\frac{i}{\sigma_s\sqrt n}
       \left.\frac{d}{dw}N_{s,w}^n\varphi(x)\right|_{w=w(z)}
       +z e^{-z^2/2}N_{s,0}^n\varphi(x).
\]
On $|z|\leq r_n$ this is bounded in absolute value by
\[
 C\|\varphi\|_\alpha\rho^n
 \{n^{-1/2}+r_ne^{r_n^2/2}\}.
\]
Choose $\delta_1$ still smaller if necessary. Since
$r_n^2/2=\delta_1^2n/2$, there is $c>0$ such that
\begin{equation}\label{eq:Nquotient}
 \sup_{|z|\leq r_n}|E(z)/z|
 \leq\sup_{|z|\leq r_n}|E'(z)|
 \leq Ce^{-cn}\|\varphi\|_\alpha.
\end{equation}
The first inequality follows by integrating $E'$ on the segment from
zero to $z$. On the lower semicircle, $|e^{izy}|\leq1$ for $y\leq0$,
and $|e^{\epsilon ibz/T}|\leq e^b$. The arc length is $\pi r_n$.
Consequently,
\[
 A_3(y,\epsilon)\leq Cr_ne^{-cn}\|\varphi\|_\alpha
 \leq Cn^{-1/2}\|\varphi\|_\alpha.
\]
No identification of the contour variable with the saddle point is
made in this bound.
\end{proof}

\paragraph{Upper semicircle and completion of the uniform bound.}
For $y>0$, put $Y=y$ and $v=\min(Y,r_n)$ and deform the upper semicircle
to the rectangle with horizontal segment $z=t+iv$. Then
\[
 \operatorname{Re}(-z^2/2+izy)=-t^2/2+v^2/2-vY,
\]
which is the same real-part formula as on the lower horizontal segment.
On a vertical segment $z=\pm r_n+it$, it becomes
$-r_n^2/2+t^2/2-tY$. Both signs of the multiplier
$e^{\epsilon ibz/T}$ remain bounded by $e^b$.
The estimates for $A_{11},A_{12},A_{21},A_{22}$ therefore hold unchanged.
The remainder estimate \eqref{eq:Nquotient} also applies to the upper disc.
Summing the four integrals in $I_3$ proves
\begin{equation}\label{(567)}
 I_3\leq Cn^{-1/2}\|\varphi\|_\alpha.
\end{equation}

It remains to bound $I_4$. For real $|t|\leq r_n$, equations
\eqref{eq:fullremainder}--\eqref{eq:eigen-gaussian} imply
\[
 |J_1(t)|+|J_2(t)|
 \leq\frac{C\|\varphi\|_\alpha}{\sqrt n}
       (|t|+|t|^3)e^{-3t^2/8}.
\]
Also $|J_3(t)|\leq C\rho^n\|\varphi\|_\alpha(1+e^{-t^2/2})$.
Hence
\[
 I_4\leq\frac{C\|\varphi\|_\alpha}{T\sqrt n}
       +C\rho^n\|\varphi\|_\alpha
 \leq Cn^{-1/2}\|\varphi\|_\alpha.
\]
Together with \eqref{(2.41)}, \eqref{(2.42)}, and \eqref{(567)}, this proves
\begin{equation}\label{eq:matrix-uniform-completed}
 \sup_y|F(y)-M_{n,s}^x\Phi(y)|
 \leq Cn^{-1/2}\|\varphi\|_\alpha.
\end{equation}
For a general complex $\varphi$, decompose the real and imaginary parts
into positive and negative parts. Taking positive parts does not increase
the supremum norm or H\"older seminorm. Applying the result four times
therefore proves \eqref{eq:matrix-uniform-completed} for every
$\varphi\in\mathcal B_\alpha$.

\subsection{Concentration and the nonuniform conclusion}
We complete the spatial estimates rather than insert a spatial factor
into a supremum smoothing remainder.

\begin{lemma}\label{lem:matrix-concentration}
Under A1--A3, for $|s|\leq s_0$, $x\in\mathcal S$, and $u\geq0$,
\begin{equation}\label{eq:matrix-concentration}
 \mathbb Q_s^x(|T_{n,s}^x|\geq u)
 \leq C\exp\{-c\min(u^2,\sqrt n\,u)\}.
\end{equation}
In particular all fixed positive moments of $T_{n,s}^x$ are bounded
uniformly in $n,s,x$.
\end{lemma}
\begin{proof}
For sufficiently small real $t$, the change of measure gives the exact
moment-generating identity
\begin{align}
 &\mathbb E_{\mathbb Q_s^x}
 e^{t(\sigma(G_n,x)-n\Lambda'(s))}\nonumber\\
 &\qquad=\frac{e^{-nt\Lambda'(s)}}{\kappa(s)^nr_s(x)}
           P_{s+t}^n(r_s)(x).\label{eq:mgfidentity}
\end{align}
The spectral gap and the uniform positive bounds on $r_s$ imply
$P_{s+t}^n(r_s)(x)\leq C\kappa(s+t)^n$. To see this also for the
remainder, decrease the real neighborhood until the bound on $L_{s+t}^n$
has exponential rate strictly smaller than $\inf_{|s+t|\leq2s_0}\kappa(s+t)$.
The rank-one term is bounded by a constant times $\kappa(s+t)^n$.
Taylor's formula now gives
\[
 \mathbb E_{\mathbb Q_s^x}
 e^{t(\sigma(G_n,x)-n\Lambda'(s))}
 \leq C e^{n[\Lambda(s+t)-\Lambda(s)-t\Lambda'(s)]}
 \leq Ce^{C_0nt^2}.
\]
For the upper tail, exponential Markov inequality bounds the probability by
$C\exp\{C_0nt^2-t\sigma_s\sqrt n\,u\}$. Choose
$t=\min(t_0,\underline\sigma u/(4C_0\sqrt n))$, decreasing $t_0$ if
necessary. If the second term is selected, this is bounded by $Ce^{-cu^2}$.
In the other case, the threshold defining that choice absorbs the quadratic
term and gives $Ce^{-c\sqrt n\,u}$. Negative $t$ gives the lower tail.
This proves \eqref{eq:matrix-concentration}. Integrating
$q u^{q-1}\mathbb Q_s^x(|T_{n,s}^x|\geq u)$ proves the moment assertion.
\end{proof}

\begin{lemma}\label{lem:spatial-conversion}
Suppose nonnegative functions $D_n(y)$ satisfy
\[
 D_n(y)\leq Cn^{-1/2},\qquad
 D_n(y)\leq C e^{-c\min(y^2,\sqrt n|y|)}.
\]
Then, for every $q>0$ and $0<\delta<1$,
\begin{equation}\label{eq:matrix-log-weight}
 D_n(y)\leq
 \frac{C_q[\log(en)]^{q/2}}{\sqrt n(1+|y|^q)}
 \leq\frac{C_{\delta,q}}{n^{\delta/2}(1+|y|^q)}.
\end{equation}
\end{lemma}
\begin{proof}
Fix $q$ and choose $K$ large enough. For all sufficiently large $n$,
$R_n=\sqrt{K\log(en)}\leq\sqrt n$. If $|y|\leq R_n$, multiplication of
the uniform bound by $1+|y|^q$ gives the first assertion. If
$R_n<|y|\leq\sqrt n$, use the exponential bound and
\[
 \sup_{u\geq R_n}(1+u^q)e^{-cu^2}\leq Cn^{-1/2};
\]
this follows by taking, for example, $K>2/c$ and absorbing the fixed
polynomial in the Gaussian exponential. If $|y|>\sqrt n$, use
$\sup_{u\geq\sqrt n}(1+u^q)e^{-c\sqrt n u}\leq Cn^{-1/2}$ for large $n$.
For the finitely many remaining $n$, the assumed exponential bound yields
a finite weighted supremum, so $C_q$ can be enlarged. Finally,
$n^{-(1-\delta)/2}[\log(en)]^{q/2}$ is bounded for fixed $\delta<1$.
\end{proof}

\begin{proof}[Completion of Theorem \ref{th2}]
Divide the approximation error by $\|\varphi\|_\alpha$, handling the zero
function separately. The first hypothesis of the last lemma follows from
\eqref{eq:matrix-uniform-completed}. For $y\leq0$, the absolute error is
at most
\[
 \|\varphi\|_\infty
 \{\mathbb Q_s^x(T_{n,s}^x\leq y)+\Phi(y)\}.
\]
For $y>0$, equality of total masses gives the exact identity
\[
 F(y)-M_{n,s}^x\Phi(y)
 =-\mathbb E_{\mathbb Q_s^x}
      [\varphi(X_n^x)\mathbf1_{\{T_{n,s}^x>y\}}]
   +M_{n,s}^x(1-\Phi(y)).
\]
Its absolute value is bounded by the corresponding two upper tails.
Equation \eqref{eq:matrix-concentration} and the Gaussian tail estimate
therefore give the second hypothesis of Lemma \ref{lem:spatial-conversion}.
Equation \eqref{eq:matrix-log-weight} proves the asserted nonuniform bound,
uniformly in $n,s,x,y$. Setting $s=0$ proves Theorem \ref{th11}.

For completeness, the Markov spectral decomposition also gives
$|M_{n,s}^x-\pi_s(\varphi)|\leq C\rho^n\|\varphi\|_\alpha$.
Thus comparison with $\pi_s(\varphi)\Phi(y)$ adds the separate term
$C\rho^n\|\varphi\|_\alpha\Phi(y)$. For $\varphi=\mathbf1$ this discrepancy
is identically zero.
\end{proof}

\section{Proof of Theorem \ref{th1}}
The proof keeps the original sequence of steps: moment estimates for the
branching martingale, exponential convergence of its logarithm, separation
of an initial block and a terminal block, the crossing-probability
decomposition, and the estimates of $J_1,J_2,J_3$.

We use $\mathfrak m(M)=\min_{r,j}M(r,j)$, $u_n=\min_jU_n(j)$, and
\[
 R_n^i=\log\|Z_n^i\|-\log A_n^i,\qquad A_0^i=1.
\]
All these logarithms are finite under H1, H2, and H5. Constants below may
depend on fixed moment orders and on the law, and are uniform in the
initial type.

\subsection{Moment inequalities and harmonic moments}
\begin{lemma}\label{lem2.1}
For independent centered real variables $Y_1,\ldots,Y_N$ and $1<p\leq2$,
\begin{equation}\label{eq:sum-moment}
 \mathbb E\left|\sum_{\ell=1}^NY_\ell\right|^p
 \leq2^p\sum_{\ell=1}^N\mathbb E|Y_\ell|^p.
\end{equation}
The inequality also holds after conditioning on a sigma-field with respect
to which the variables are conditionally independent and centered.
For $p>2$, the corresponding bound
$C_pN^{p/2-1}\sum_\ell\mathbb E|Y_\ell|^p$ is valid.
\end{lemma}
\begin{proof}
The first assertion is the von Bahr--Esseen inequality \cite{refVBE};
the enlarged constant $2^p$ suffices here. It applies to each conditional
product law as well. For the second assertion, symmetrize with independent
copies and then introduce independent symmetric signs. The conditional
Khintchine moment bound is at most $C_p(\sum_\ell|Y_\ell-Y_\ell'|^2)^{p/2}$.
The elementary inequality
$(\sum_\ell a_\ell^2)^{p/2}\leq N^{p/2-1}\sum_\ell |a_\ell|^p$
and $|a-b|^p\leq2^{p-1}(|a|^p+|b|^p)$ give the result.
Only the range $1<p\leq2$ is needed below.
\end{proof}

For the quenched and annealed Laplace transforms of $W^i$, write
\[
 \phi_\xi^i(t)=\mathbb E_\xi e^{-tW^i},\qquad
 \phi^i(t)=\mathbb E e^{-tW^i}.
\]
\begin{lemma}\label{lem3.1:retained2}
Under H5 there are $a>0,C<\infty$ such that, uniformly in $i$,
\begin{align}
 \phi^i(t)&\leq Ct^{-a}\quad(t>0),\label{31}\\
 \mathbb P(W^i\leq x)&\leq Cx^a\quad(x>0),\qquad
 \mathbb E(W^i)^{-a}\leq C.\label{32}
\end{align}
Moreover, $\sup_n\mathbb E(W_n^i)^{-a}\leq C$.
\end{lemma}
\begin{proof}
Take $a$ no larger than the exponent in H5. Negative moments of lower
orders are finite by H\"older's inequality. The elementary bound
$\sup_{v>0}v^ae^{-v}<\infty$ gives
$\phi^i(t)\leq Ct^{-a}\mathbb E(W^i)^{-a}$.
Markov's inequality applied to $(W^i)^{-a}$ gives the distributional
bound. The negative moment itself is supplied by H5; it is not inferred
at its critical exponent from the distributional bound.

Since $\mathbb E W^i=1=\mathbb E W_n^i$ and $W_n^i\to W^i$ almost surely,
the nonnegative martingale converges in $L^1$ and
$W_n^i=\mathbb E(W^i\mid\mathcal F_n)$. The function $w\mapsto w^{-a}$
is convex, so conditional Jensen gives
\[
 \mathbb E(W_n^i)^{-a}
 \leq\mathbb E\,\mathbb E((W^i)^{-a}\mid\mathcal F_n)
 =\mathbb E(W^i)^{-a}.
\]
\end{proof}

\begin{lemma}\label{lem3.3:retained2}
Under H1, H2, and H5, there exists $b_0>0$ such that
\begin{equation}\label{eq:log-exponential}
 \sup_{n\geq0,i}\mathbb E e^{b_0|\log W_n^i|}
       +\max_i\mathbb E e^{b_0|\log W^i|}<\infty.
\end{equation}
In particular, all fixed positive moments of these logarithms are finite
and uniformly bounded.
\end{lemma}
\begin{proof}
For $0<b_0\leq\min(a,1)$, concavity gives
$\mathbb E(W_n^i)^{b_0}\leq1$ and $\mathbb E(W^i)^{b_0}\leq1$.
The preceding lemma bounds the corresponding negative moments.
Using $e^{b_0|\log w|}\leq w^{b_0}+w^{-b_0}$ proves
\eqref{eq:log-exponential}.

To connect this directly with the original tail-integral calculation, for
every $q>0$ Tonelli's theorem gives
\begin{align}
 \mathbb E[(-\log W_n^i)_+^q]
 &=q\int_0^\infty t^{q-1}\mathbb P(W_n^i<e^{-t})\,dt\nonumber\\
 &\leq Cq\int_0^\infty t^{q-1}e^{-at}\,dt<\infty.\label{333}
\end{align}
The positive part satisfies
$\mathbb P(\log W_n^i>t)\leq e^{-t}\mathbb E W_n^i=e^{-t}$, so the same
integral argument applies. Both bounds are uniform in $n,i$.
For $W^i$, use the same negative moment and $\mathbb E W^i=1$.
This argument treats $0<q<1$ and $q\geq1$ without any equality of a
finite-time supremum with a limiting moment.
\end{proof}

\begin{lemma}\label{lem:population-correction}
Under H1, H2, and H5, for some $b>0$,
\begin{equation}\label{eq:R-exponential}
 \sup_{n\geq0,i}\mathbb E e^{b|R_n^i|}<\infty.
\end{equation}
The variables $H_n=\log(\|M_n\|/\mathfrak m(M_n))$ and
$V_n=-\log u_n$ also have uniformly bounded exponential moments of
some positive order.
\end{lemma}
\begin{proof}
Iterating \eqref{2.3} gives
$\Lambda_{0,n-1}U_0(i)=\langle M_{0,n-1}(i,\cdot),U_n\rangle$.
A weighted average of coordinates of $U_n$ lies between $u_n$ and one.
Thus the original population comparison reads
\begin{equation}\label{eq:population-comparison}
 u_n\frac{\|Z_n^i\|}{A_n^i}\leq W_n^i
 \leq u_n^{-1}\frac{\|Z_n^i\|}{A_n^i},\qquad
 |R_n^i|\leq|\log W_n^i|+V_n.
\end{equation}
The pseudo-eigenvector equation \eqref{2.3} gives, for every coordinate,
\begin{equation}\label{3344}
 U_n(j)=\frac{(M_nU_{n+1})(j)}{\|M_nU_{n+1}\|}
 \geq\frac{\mathfrak m(M_n)}{\|M_n\|}.
\end{equation}
Consequently $0\leq V_n\leq H_n$. For $0<c\leq\eta/2$,
H\"older's inequality and H2 yield
\begin{align}
 \mathbb E e^{cH_n}
 &=\mathbb E\{\|M_n\|^c\mathfrak m(M_n)^{-c}\}\nonumber\\
 &\leq(\mathbb E\|M_0\|^{2c})^{1/2}
       (\mathbb E\mathfrak m(M_0)^{-2c})^{1/2}<\infty.\label{eq:H-exponential}
\end{align}
Here $\mathfrak m(M_0)^{-\eta}\leq\sum_{r,j}M_0(r,j)^{-\eta}$.
Choosing $b>0$ with $2b\leq b_0$ and $2b\leq\eta/2$ and applying
Cauchy--Schwarz to \eqref{eq:population-comparison} proves
\eqref{eq:R-exponential}. No independence between $W_n^i$ and $U_n$ is
assumed in this argument.
\end{proof}

\subsection{Exponential convergence of the logarithmic martingale}
We now supply the convergence estimate used in the original truncation
step, including its dependence on the offspring moment in H2.
\begin{lemma}\label{Lemma 4}
Under H1, H2, H5, and $\gamma>0$, there are $C<\infty$ and
$\rho\in(0,1)$ such that
\begin{equation}\label{zhishushoulian}
 \max_i\mathbb E|\log W_n^i-\log W^i|\leq C\rho^n,\qquad n\geq0.
\end{equation}
\end{lemma}
\begin{proof}
We give the fractional-moment estimate for martingale increments first.
The transfer operator of the transpose matrices $M_j^{\mathsf T}$ has
analytic leading eigenvalue, whose logarithm we denote by $\Lambda_M(t)$.
It satisfies $\Lambda_M(0)=0$ and $\Lambda_M'(0)=\gamma>0$.
Thus, for all sufficiently small $\zeta>0$,
\[
 \Lambda_M(-\zeta)<-\gamma\zeta/2.
\]
The spectral decomposition, uniformly over the finitely many starting
vectors $e_i$, gives
\begin{equation}\label{eq:A-negative}
 \mathbb E(A_n^i)^{-\zeta}\leq C_\zeta e^{-c_\zeta n}.
\end{equation}
Indeed the left side is $(P_{-\zeta}^n\mathbf1)(e_i)$ for this transpose
law. The remainder is exponentially smaller after shrinking $\zeta$.
This also proves the estimate for $n=0$ after changing the constant.

Let $\Delta_n^i=W_{n+1}^i-W_n^i$ and
$Q_n^i=\Lambda_{0,n-1}U_0(i)$. Conditional on the environment and the
population up to time $n$,
\[
 \Delta_n^i=\frac{1}{\lambda_nQ_n^i}
 \sum_{r=1}^d\sum_{\ell=1}^{Z_n^i(r)}
 \langle N_{\ell,n}^r-M_n(r,\cdot),U_{n+1}\rangle .
\]
The summands are independent and centered under this conditional law.
For $p\in(1,2]$ from H2, the coordinate moment definition and a
deterministic inequality imply
\begin{align*}
 &\mathbb E_\xi
 |\langle N_{1,n}^r-M_n(r,\cdot),U_{n+1}\rangle|^p\\
 &\quad\leq d^{p-1}\theta_n(p)^p
             \sum_j(M_n(r,j)U_{n+1}(j))^p\\
 &\quad\leq C_d\theta_n(p)^p
              \langle M_n(r,\cdot),U_{n+1}\rangle^p
 =C_d\theta_n(p)^p\lambda_n^pU_n(r)^p .
\end{align*}
Apply Lemma \ref{lem2.1} and then average the population under the
quenched law. Since $U_n(r)^p\leq U_n(r)$,
\begin{align}
 \mathbb E_\xi|\Delta_n^i|^p
 &\leq\frac{C\theta_n(p)^p}{(Q_n^i)^p}
             \sum_r M_{0,n-1}(i,r)U_n(r)^p\nonumber\\
 &\leq C\theta_n(p)^p(Q_n^i)^{1-p}
 \leq C\theta_n(p)^pu_n^{1-p}(A_n^i)^{1-p}.\label{eq:increment-quenched}
\end{align}
The same bound is valid at $n=0$, with $A_0^i=1$.

Choose $r_0\in(0,1]$ sufficiently small and put
$\zeta=(p-1)r_0/p$. Conditional Jensen yields
\[
 \mathbb E_\xi|\Delta_n^i|^{r_0}
 \leq C\theta_n(p)^{r_0}u_n^{-\zeta}(A_n^i)^{-\zeta}.
\]
Here $A_n^i$ depends on $\xi_0,\ldots,\xi_{n-1}$, whereas the pair
$(\theta_n(p),u_n)$ depends on $\xi_n,\xi_{n+1},\ldots$.
These environmental blocks are independent. With
$2r_0\leq\eta$ and $2\zeta\leq\eta/2$, equations
\eqref{eq:H-exponential} and H2 show that
\[
 \mathbb E[\theta_n(p)^{r_0}u_n^{-\zeta}]
 \leq(\mathbb E\theta_0(p)^{2r_0})^{1/2}
      (\mathbb E u_n^{-2\zeta})^{1/2}\leq C.
\]
Choose $r_0$ still smaller so that \eqref{eq:A-negative} applies.
It follows that
\begin{equation}\label{eq:increment-fractional}
 \mathbb E|\Delta_n^i|^{r_0}\leq C\rho_0^n
 \quad\hbox{for some }\rho_0<1.
\end{equation}
Because $r_0\leq1$, subadditivity and Fatou's lemma now give
\begin{equation}\label{eq:W-fractional}
 \mathbb E|W^i-W_n^i|^{r_0}
 \leq\sum_{j=n}^\infty\mathbb E|\Delta_j^i|^{r_0}
 \leq C\rho_0^n.
\end{equation}

Finally take $0<\beta\leq1$ such that $2\beta\leq\min(r_0,a)$.
For $u,v>0$,
\begin{equation}\label{eq:log-holder}
 |\log u-\log v|
 \leq C_\beta|u-v|^\beta(u^{-\beta}+v^{-\beta}).
\end{equation}
To verify it when $u\geq v$, apply
$\log(1+t)\leq C_\beta t^\beta$ with $t=(u-v)/v$; the other case is
symmetric. Cauchy--Schwarz, Lemma \ref{lem3.1:retained2}, and
\eqref{eq:W-fractional} therefore yield
\begin{align*}
 \mathbb E|\log W_n^i-\log W^i|
 &\leq C\{\mathbb E|W_n^i-W^i|^{2\beta}\}^{1/2}\\
 &\leq C\{\mathbb E|W_n^i-W^i|^{r_0}\}^{\beta/r_0}
 \leq C\rho_0^{n\beta/r_0}.
\end{align*}
This proves \eqref{zhishushoulian}. In particular this rate has been
derived using the offspring moment, rather than assumed from H5 alone.
\end{proof}

\subsection{Normalization, concentration, and the two end blocks}
Let
\[
 S_n^i=\frac{\log A_n^i-n\gamma}{\sigma\sqrt n},\qquad
 Y_n^i=\frac{\log\|Z_n^i\|-n\gamma}{\sigma\sqrt n}.
\]
For $q>0$ define
\begin{equation}\label{eq:b-n}
 b_n(q)=\frac{[\log(en)]^{q/2}}{\sqrt n}.
\end{equation}
We will prove the two crossing bounds with this explicit error factor.

\begin{lemma}\label{lem:population-concentration}
Under the hypotheses of Theorem \ref{th1}, uniformly in $n,i$ and $u\geq0$,
\begin{equation}\label{eq:population-tails}
 \mathbb P(|S_n^i|\geq u)+\mathbb P(|Y_n^i|\geq u)
 \leq Ce^{-c\min(u^2,\sqrt n\,u)}.
\end{equation}
Every fixed positive moment of $S_n^i$ is uniformly bounded.
\end{lemma}
\begin{proof}
For $g_j=M_{j-1}^{\mathsf T}$ the product is exactly
$G_n=M_{0,n-1}^{\mathsf T}$ and its norm cocycle at $e_i$ equals
$\log A_n^i$. H2 gives a positive moment of $\|g_1\|$ and a negative
moment of its positive-cone lower norm: use
$\|M_0^{\mathsf T}\|\leq d\|M_0\|$ and
$\iota(M_0^{\mathsf T})\geq d\,\mathfrak m(M_0)$.
The matrices are strictly positive almost surely, so the spectral and
concentration hypotheses of Section 3 hold. The growth exponent is
$\gamma$: transposition changes the chosen operator norm by at most
a dimension-dependent factor, and reversing a finite i.i.d. sequence
preserves its distribution. The variance is \eqref{eq:varbranch}.
Lemma \ref{lem:matrix-concentration} at $s=0$ proves the bound for $S_n^i$.

Since $Y_n^i=S_n^i+R_n^i/(\sigma\sqrt n)$, a union bound and
\eqref{eq:R-exponential} give
\[
 \mathbb P(|Y_n^i|\geq u)
 \leq \mathbb P(|S_n^i|\geq u/2)
       +\mathbb P(|R_n^i|\geq\sigma\sqrt n\,u/2).
\]
The second term is bounded by $Ce^{-c\sqrt n u}$, which is no larger,
up to a change of constants, than the right side of
\eqref{eq:population-tails}. Integrating the first tail proves the
moment assertion.
\end{proof}

For the rest of the block argument take $n\geq16$,
$m=\lfloor\sqrt n\rfloor$, $k=m+1$, and $N=n-k\geq n/2$.
For this fixed final $n$ use the common normalization
\begin{equation}\label{eq:block-normalization}
 S_{a,b}^v=\frac{\log\|M_{a,b-1}^{\mathsf T}v\|-(b-a)\gamma}
                    {\sigma\sqrt n},\qquad 0\leq a\leq b\leq n,
 \quad v\in\mathcal S.
\end{equation}
An empty product is the identity. Put
\[
 X_k^{e_i}=\frac{M_{0,k-1}^{\mathsf T}e_i}
                   {\|M_{0,k-1}^{\mathsf T}e_i\|},\qquad
 s_n^i=S_{0,k}^{e_i}.
\]
The exact cocycle decomposition is
\begin{equation}\label{eq:block-exact}
 S_n^i=s_n^i+S_{k,n}^{X_k^{e_i}}.
\end{equation}
There is no extra factor $\sqrt{k/n}$ in this equation because
\eqref{eq:block-normalization} already uses $\sqrt n$ in both terms.

Define the two boundary shifts
\begin{equation}\label{eq:B-boundaries}
 B_{m,n}^{i,-}=\frac{R_m^i-H_m-V_n}{\sigma\sqrt n},
 \qquad
 B_{m,n}^{i,+}=\frac{R_m^i+H_m+V_n}{\sigma\sqrt n}.
\end{equation}
The matrix in $H_m$ is $M_m$, not $M_n$. It is the first matrix in the
future defining $U_m$, and it lies in the initial block ending at $k-1=m$.
For every fixed $q>0$, the preceding moment lemmas imply
\begin{align}
 \mathbb E|B_{m,n}^{i,\pm}|^q&\leq C_qn^{-q/2},\label{eq:B-moments}\\
 \mathbb E|s_n^i|^q&\leq C_q(k/n)^{q/2}\leq C_q.\label{eq:early-moments}
\end{align}
The second assertion follows by expressing $s_n^i$ as
$\sqrt{k/n}\,S_k^i$ and applying \eqref{eq:population-tails} at length $k$.

\paragraph{The independence used in conditioning.}
Let $\mathscr P_k$ contain the environments $\xi_0,\ldots,\xi_{k-1}$
and the offspring variables of generations below $k$, let
$\mathscr T_n=\sigma(\xi_j:j\geq n)$, and let
$\mathscr C_{k,n}=\sigma(\xi_j:k\leq j<n)$.
The middle environmental block $\mathscr C_{k,n}$ is independent of
$\mathscr P_k\vee\mathscr T_n$. Indeed, given the environment, the
conditional offspring laws in $\mathscr P_k$ depend only on the
environmental coordinates below $k$, and the environment is i.i.d.
Taking conditional expectations of products of bounded functions
therefore gives the stated factorization.

Now $X_k^{e_i},s_n^i,R_m^i,H_m$ are $\mathscr P_k$-measurable,
while $V_n$ is $\mathscr T_n$-measurable. Thus the middle matrix product
is independent of the triple
$(X_k^{e_i},s_n^i,B_{m,n}^{i,\pm})$. This independence concerns the matrix
block; the random starting state must still be retained in its conditional
law. It does not assert that the full martingale correction is independent
of the environment.

\subsection{The crossing-probability lemma}
\begin{lemma}\label{000}
Under the hypotheses of Theorem \ref{th1}, for every $q>0$ and $n\geq1$,
\begin{align}
 \mathbb P(Y_n^i\leq x,\ S_n^i>x)
 &\leq\frac{C_qb_n(q)}{1+|x|^q},\label{4.1w}\\
 \mathbb P(Y_n^i>x,\ S_n^i\leq x)
 &\leq\frac{C_qb_n(q)}{1+|x|^q}.\label{4.2w}
\end{align}
In particular both probabilities are bounded by
$C_{\delta,q}n^{-\delta/2}(1+|x|^q)^{-1}$ for $0<\delta<1$.
\end{lemma}
\begin{proof}
We first work in $|x|\leq\sqrt n$ with $n\geq16$ and the blocks above.
Let
\[
 L_{j,n}^i=\frac{\log W_j^i}{\sigma\sqrt n},\qquad
 \varepsilon_n=\frac1{\sigma\sqrt n},\qquad
 E_{m,n}^i=\{|\log W_n^i-\log W_m^i|\leq1\}.
\]
Markov's inequality and Lemma \ref{Lemma 4} give
\begin{align}
 \mathbb P((E_{m,n}^i)^c)
 &\leq\mathbb E|\log W_n^i-\log W_m^i|\nonumber\\
 &\leq\mathbb E|\log W_n^i-\log W^i|
       +\mathbb E|\log W_m^i-\log W^i|
 \leq C\rho^m.\label{eq:exceptional-probability}
\end{align}
On the present range this has the valid spatial bound
\begin{equation}\label{eq:exceptional-weight}
 C\rho^m\leq\frac{C_qn^{-1/2}}{1+|x|^q}.
\end{equation}
To check it, multiply by $\sqrt n(1+|x|^q)$ and use
$|x|^q\leq n^{q/2}$ and
$\sup_{n\geq16}n^{(q+1)/2}\rho^{\lfloor\sqrt n\rfloor}<\infty$.
No such deduction is made for unrestricted $x$.

The population comparison \eqref{eq:population-comparison}, first at $n$
and then at $m$, together with $V_m\leq H_m$, shows that on $E_{m,n}^i$,
\begin{equation}\label{6099}
 S_n^i+B_{m,n}^{i,-}-\varepsilon_n
 \leq Y_n^i
 \leq S_n^i+B_{m,n}^{i,+}+\varepsilon_n .
\end{equation}
For example the lower estimate follows from
$\log\|Z_n^i\|\geq\log A_n^i+\log W_n^i-V_n$,
$\log W_n^i\geq\log W_m^i-1$, and
$\log W_m^i\geq R_m^i-V_m\geq R_m^i-H_m$.
The upper estimate follows from the three reverse inequalities.
This verifies exactly which boundary matrix is required.

Let $\nu_{m,n}^{i,-}$ be the joint law of
$(X_k^{e_i},s_n^i,B_{m,n}^{i,-})$, and define
\[
 G_{k,n}^v(z)=\mathbb P(S_{k,n}^v\leq z).
\]
The independence just proved and \eqref{eq:block-exact} imply
\begin{align}
 &\mathbb P(Y_n^i\leq x,\ S_n^i>x)\nonumber\\
 &\quad\leq
 \int_{\mathcal S\times\mathbb R^2}
 \mathbf1_{\{t\leq\varepsilon_n\}}
 \{G_{k,n}^v(x-s-t+\varepsilon_n)-G_{k,n}^v(x-s)\}
 \,\nu_{m,n}^{i,-}(dv,ds,dt)
 +C\rho^m.\label{4.4w}
\end{align}
This is an integral of a conditional probability with the starting
state $v$ kept fixed. Its validity follows from independence of disjoint
blocks, not from an independence assertion about $W_m^i$ itself.

\paragraph{Approximation of the middle block.}
Write $a_n=\sqrt{n/N}$. By i.i.d. environment and normalization,
$G_{k,n}^v(z)$ is the distribution function of a length-$N$ standardized
transpose cocycle evaluated at $a_nz$. Thus Theorem \ref{th11}, in its
explicit logarithmic form \eqref{eq:matrix-log-weight}, gives
\begin{equation}\label{4.24}
 |G_{k,n}^v(z)-\Phi(a_nz)|
 \leq\frac{C_qb_n(q)}{1+|z|^q}
\end{equation}
uniformly in $v,z$. Here $N\geq n/2$ and $1\leq a_n\leq\sqrt2$.
Also $a_n-1\leq Ck/n\leq C/\sqrt n$. Since $a_n\geq1$, the mean
value theorem and the monotonicity of the normal density away from zero
yield
\begin{align}
 |\Phi(a_nz)-\Phi(z)|
 &\leq C(k/n)|z|e^{-z^2/2}\nonumber\\
 &\leq\frac{C_qn^{-1/2}}{1+|z|^q}.\label{4.25}
\end{align}
Combining \eqref{4.24}--\eqref{4.25} gives
\begin{equation}\label{eq:middle-cdf}
 |G_{k,n}^v(z)-\Phi(z)|
 \leq\frac{C_qb_n(q)}{1+|z|^q}.
\end{equation}
In particular every spatial exponent used below is supplied by the proved
matrix theorem; no change from one exponent to a stronger one is implicit.

\paragraph{The decomposition into $J_1,J_2,J_3$.}
Under the joint law in \eqref{4.4w} set
$h=(\varepsilon_n-t)_+$. The zero value of $h$ makes the interval empty
when $t>\varepsilon_n$. Equation \eqref{eq:middle-cdf} then bounds the
integral by
\begin{equation}\label{4.26}
 J_1+J_2+J_3,
\end{equation}
where, with expectations now under that joint law,
\begin{align*}
 J_1&=\mathbb E\{\Phi(x-s+h)-\Phi(x-s)\},\\
 J_2&=C_qb_n(q)\mathbb E(1+|x-s|^q)^{-1},\\
 J_3&=C_qb_n(q)\mathbb E(1+|x-s+h|^q)^{-1}.
\end{align*}
The bounds \eqref{eq:B-moments} imply, for every $a>0$,
\begin{equation}\label{eq:h-moments}
 \mathbb E h^a\leq C_an^{-a/2}.
\end{equation}

\emph{Control of $J_1$.}
Keep the original further splitting, now with justified joint moment
bounds. Put $d_x=1+|x|/4$. A deterministic Gaussian-density estimate gives
\begin{align}
 \Phi(x-s+h)-\Phi(x-s)
 &\leq Ch e^{-c x^2}
       +Ch\,\mathbf1_{\{|s|>d_x\}}
       +Ch\,\mathbf1_{\{h>d_x\}}.\label{eq:gaussian-split}
\end{align}
For $|x|\geq8$, if neither indicator occurs, every point of the interval
between $x-s$ and $x-s+h$ has absolute value at least $|x|/4$.
Integrating the density proves the estimate in that case. For $|x|<8$,
enlarge $C$ and use the bounded density. Denote the three expectations by
$J_{11},J_{12},J_{13}$, so that
\begin{equation}\label{4.27}
 J_1\leq J_{11}+J_{12}+J_{13}.
\end{equation}
From \eqref{eq:h-moments},
\begin{equation}\label{4.28}
 J_{11}\leq Cn^{-1/2}e^{-cx^2}
 \leq\frac{C_qn^{-1/2}}{1+|x|^q}.
\end{equation}
Cauchy--Schwarz and Markov's inequality, using the moment of order $2q$
from \eqref{eq:early-moments}, give
\begin{align}
 J_{12}
 &\leq C(\mathbb E h^2)^{1/2}
          \mathbb P(|s|>d_x)^{1/2}\nonumber\\
 &\leq C_qn^{-1/2}d_x^{-q}
 \leq\frac{C_qn^{-1/2}}{1+|x|^q}.\label{4.29}
\end{align}
The same estimate is valid for any fixed $q>0$. The available exponential
moments allow the required order $2q$, so no unsupported relation between
$\tau,\iota,\delta'$ is needed. Finally,
\begin{align}
 J_{13}
 &\leq C d_x^{-q}\mathbb E h^{q+1}
 \leq C_q d_x^{-q}n^{-(q+1)/2}
 \leq\frac{C_qn^{-1/2}}{1+|x|^q}.\label{4.33}
\end{align}
This proves
\begin{equation}\label{4.34}
 J_1\leq\frac{C_qn^{-1/2}}{1+|x|^q}.
\end{equation}

\emph{Control of $J_2$.}
For every $q>0$ there is a constant $C_q$ such that
\begin{equation}\label{eq:translation-weight}
 \frac1{1+|x-a|^q}
 \leq\frac{C_q(1+|a|^q)}{1+|x|^q},\qquad x,a\in\mathbb R.
\end{equation}
Indeed, $|x|^q\leq C_q(|x-a|^q+|a|^q)$ and multiplication by
$(1+|x-a|^q)^{-1}$ proves the claim. It follows that
\begin{align}
 J_2
 &\leq\frac{C_qb_n(q)}{1+|x|^q}\mathbb E(1+|s|^q)
 \leq\frac{C_qb_n(q)}{1+|x|^q}.\label{4.36}
\end{align}
This bound applies to the whole joint law and requires no unproved tail
expansion for the early block.

\emph{Control of $J_3$.}
Apply \eqref{eq:translation-weight} with $a=s-h$ and use
$|s-h|^q\leq C_q(|s|^q+h^q)$. Equations
\eqref{eq:early-moments} and \eqref{eq:h-moments} yield
\begin{align}
 J_3
 &\leq\frac{C_qb_n(q)}{1+|x|^q}
           \mathbb E(1+|s|^q+h^q)
 \leq\frac{C_qb_n(q)}{1+|x|^q}.\label{4.37}
\end{align}
Combining \eqref{4.4w}, \eqref{eq:exceptional-weight},
\eqref{4.34}, \eqref{4.36}, and \eqref{4.37} proves
\begin{equation}\label{4.38}
 \mathbb P(Y_n^i\leq x,\ S_n^i>x)
 \leq\frac{C_qb_n(q)}{1+|x|^q},
 \qquad |x|\leq\sqrt n,\quad n\geq16.
\end{equation}

\paragraph{The reverse crossing.}
The upper bound in \eqref{6099} implies, on $E_{m,n}^i$,
\[
 \{Y_n^i>x,\ S_n^i\leq x\}
 \subseteq\{S_n^i\leq x,\ S_n^i+B_{m,n}^{i,+}+\varepsilon_n>x\}.
\]
Let $\nu_{m,n}^{i,+}$ be the corresponding joint law and
$h=(t+\varepsilon_n)_+$. The conditional interval integral is
\[
 \int\{G_{k,n}^v(x-s)-G_{k,n}^v(x-s-h)\}
            \,\nu_{m,n}^{i,+}(dv,ds,dt).
\]
The interval has length $h$, which satisfies \eqref{eq:h-moments}.
Its Gaussian comparison is now
$\Phi(x-s)-\Phi(x-s-h)$.
The same density estimate as \eqref{eq:gaussian-split} holds because
the absolute displacement from $x$ is at most $|s|+h$.
Its two error weights are bounded by \eqref{eq:translation-weight}
with shifts $s$ and $s+h$. Thus all the $J_{11},J_{12},J_{13},J_2,J_3$
bounds just proved apply, and \eqref{4.2w} follows on the same central
range.

\paragraph{Far tails and small generations.}
For $x>\sqrt n$, each crossing event is contained either in
$\{S_n^i>x\}$ or in $\{Y_n^i>x\}$, respectively.
For $x<-\sqrt n$, use $\{Y_n^i\leq x\}$ or $\{S_n^i\leq x\}$.
Equation \eqref{eq:population-tails} bounds either probability by
$Ce^{-c\sqrt n|x|}$. For every fixed $q>0$,
\[
 \sup_{\substack{n\geq16\\u>\sqrt n}}
 \sqrt n(1+u^q)e^{-c\sqrt n u}<\infty.
\]
For example, split the exponential in half; one factor absorbs $u^q$
and the other absorbs $\sqrt n$ since $\sqrt n u\geq n$.
This proves both crossing bounds in the far tails.
For the finitely many $1\leq n<16$, the same concentration estimate
gives a finite weighted supremum of each crossing probability.
Enlarging $C_q$ proves the result for all $n$ and all real $x$.
The algebraic-rate consequence follows by absorbing the logarithm as
in Lemma \ref{lem:spatial-conversion}.
\end{proof}

\subsection{Completion of the main theorem}
\begin{proof}[Proof of Theorem \ref{th1}]
The transpose identity used above and Theorem \ref{th11}, with terminal
weight $\varphi=\mathbf1$, give, for every $r>0$,
\begin{equation}\label{01w}
 \left|\mathbb P(S_n^i\leq x)-\Phi(x)\right|
 \leq\frac{C_rb_n(r)}{1+|x|^r}.
\end{equation}
The two event partitions yield the exact equality
\begin{align*}
 \mathbb P(Y_n^i\leq x)-\mathbb P(S_n^i\leq x)
 &=\mathbb P(Y_n^i\leq x,\ S_n^i>x)\\
 &\quad-\mathbb P(Y_n^i>x,\ S_n^i\leq x).
\end{align*}
Lemma \ref{000} therefore proves
\begin{equation}\label{02w}
 |\mathbb P(Y_n^i\leq x)-\mathbb P(S_n^i\leq x)|
 \leq\frac{C_rb_n(r)}{1+|x|^r}.
\end{equation}
Combining \eqref{01w}--\eqref{02w} proves in fact
\begin{equation}\label{eq:main-strengthened-log}
 |\mathbb P(Y_n^i\leq x)-\Phi(x)|
 \leq\frac{C_r[\log(en)]^{r/2}}{\sqrt n(1+|x|^r)}.
\end{equation}
Fix $0<\delta<1$ and $r>0$. Set
\[
 K_{\delta,r}:=\sup_{t\geq1}
 t^{-(1-\delta)/2}[\log(et)]^{r/2}<\infty.
\]
To see finiteness, write $t=e^u$ with $u\geq0$; the expression is
$e^{-(1-\delta)u/2}(1+u)^{r/2}$, which is bounded on $[0,\infty)$.
Consequently the intermediate estimate \eqref{eq:main-strengthened-log}
implies
\[
 |\mathbb P(Y_n^i\leq x)-\Phi(x)|
 \leq \frac{C_rK_{\delta,r}}{n^{\delta/2}(1+|x|^r)}.
\]
Absorb $K_{\delta,r}$ into $C_{\delta,r}$ to obtain \eqref{eq:mainalg}. Setting $r=1+\delta'$ gives the spatial exponent
originally sought, for every $0<\delta'<\delta<1$.
The same fixed exponent $r$ is used in the matrix estimate, both crossing
bounds, and the final comparison. The proof covers every real $x$.
\end{proof}

\section*{Acknowledgements}This work was supported by the National Natural Science Foundation of China (Grant No.12271062), High-level Talent Research Startup Project of Hunan First
Normal University (No. 2026KYQD2008).

\end{document}